\documentclass[11pt]{article}
\usepackage[T1]{fontenc}
\usepackage{lmodern,microtype}
\usepackage[a4paper,margin=28mm]{geometry}
\usepackage{amsmath,amssymb,amsthm,mathtools}
\usepackage{enumitem,aliascnt,needspace}
\usepackage[hidelinks]{hyperref}
\usepackage[nameinlink,noabbrev,capitalise]{cleveref}
\numberwithin{equation}{section}
\newtheorem{theorem}{Theorem}[section]
\newaliascnt{lemma}{theorem}
\newtheorem{lemma}[lemma]{Lemma}
\aliascntresetthe{lemma}
\newaliascnt{proposition}{theorem}
\newtheorem{proposition}[proposition]{Proposition}
\aliascntresetthe{proposition}
\newaliascnt{corollary}{theorem}
\newtheorem{corollary}[corollary]{Corollary}
\aliascntresetthe{corollary}
\theoremstyle{definition}
\newaliascnt{definition}{theorem}
\newtheorem{definition}[definition]{Definition}
\aliascntresetthe{definition}
\newcommand{\Z}{\mathbb Z}
\newcommand{\C}{\mathbb C}
\newcommand{\Q}{\mathbb Q}
\newcommand{\one}{\mathbf 1}
\DeclareMathOperator{\supp}{supp}
\DeclareMathOperator{\ord}{ord}
\DeclareMathOperator{\lcm}{lcm}
\setlist{itemsep=2pt,topsep=4pt}
\hypersetup{pdftitle={Positive-definite weak tilings in cyclic groups},pdfauthor={Shilei Fan and Gergely Kiss}}
\title{Positive-definite weak tilings in cyclic groups}
\author{Shilei Fan \and Gergely Kiss}
\date{December 9, 2026}

\begin{document}
\maketitle
\begin{abstract}
Let $p<q$ be primes and let $K,H\ge0$. We prove that a nonempty subset of $\Z_{p^Kq^H}$ that pd-tiles the group also tiles it by translations. In particular, spectral sets and tiles coincide in $\Z_{p^Kq^H}$. For a minimal counterexample we use the cube rule on the projected multisets $S_{p^i q^j}$ and the restrictions on $S-S$ imposed by a pd-tiling complement. Let $t$ be the least exponent for which $\Phi_{q^t}\nmid m_S$. We show that, within each residue class modulo $q^{t-1}$, all points of $S$ lie in one residue class modulo $q^t$. Deleting the corresponding base-$q$ digit gives a counterexample in a smaller cyclic group. We also construct a set of $10800{}=2^4\cdot3^3\cdot5^2$ elements in $\Z_{324000}$ that pd-tiles the group but neither tiles it nor is spectral. Since $324000=2^5\cdot3^4\cdot5^3$, the implication from pd-tiling to tiling does not extend to all cyclic groups with three distinct prime divisors.
\end{abstract}
\noindent\textbf{2020 Mathematics Subject Classification.} Primary 43A40. Secondary 05B45, 11B75, 42A65.\\
\textbf{Keywords.} Positive-definite weak tiling, cyclic group, tiling complement, spectral set, cyclotomic polynomial.
\setcounter{tocdepth}{1}
\tableofcontents
\newpage

\section{Introduction}\label{sec:introduction}
Let $G$ be a finite abelian group and $S,T\subseteq G$. We write $S\oplus T=G$ if every element of $G$ has a unique representation as $s+t$ with $s\in S$ and $t\in T$. In this case $S$ is a \textbf{tile} of $G$, and $T$ is a \textbf{tiling complement} of $S$. Write $\widehat G$ for the \textbf{character group} of $G$. A set $S\subseteq G$ is \textbf{spectral} if there is a set $\Lambda\subseteq\widehat G$ whose restrictions to $S$ form an orthogonal basis of $\ell^2(S)$. We call $\Lambda$ a \textbf{spectrum} of $S$, and $(S,\Lambda)$ a \textbf{spectral pair}. Fuglede's conjecture asks whether spectral sets and tiles coincide \cite{Fuglede}. For cyclic groups of order $p^Kq^H$, the tile-to-spectral direction follows from Coven--Meyerowitz and \L aba \cite{CM,Laba}. The other direction was established for $p^Kq$ in \cite{MK} and for $p^Kq^2$ in \cite{KMSV}. See \cite{Mal} for further cases and reductions.

The connection between spectral sets and weak tiling was developed in \cite{KLM}. We use the finite-group formulation of Kiss, Matolcsi, Matolcsi and Somlai \cite{KMMS}, with the terminology of \cite{functional}.
We write $\one_E$ for the indicator function of $E$, use convolution with respect to counting measure, and write $\widehat h$ for the Fourier transform of $h$. The precise Fourier convention is given in \cref{sec:notation}.

\begin{definition}\label{def:pd}
A nonempty set $S\subseteq G$ \textbf{pd-tiles} $G$ if there is a function $h:G\to\mathbb R$ such that
\begin{equation}\label{eq:pd}
h\ge0,\qquad h(0)=1,\qquad \widehat h\ge0,\qquad \one_S*h=\one_G.
\end{equation}
We call $h$ a \textbf{pd-tiling complement} of $S$. The group $G$ is \textbf{pd-flat} if every set that pd-tiles $G$ also tiles $G$.
\end{definition}

The condition $\widehat h\ge0$ means that $h$ is positive definite. If $\delta_0$ denotes the unit mass at the identity, then $\mu=h-\delta_0\ge0$ and \eqref{eq:pd} gives $\one_S*\mu=\one_{G\setminus S}$. Thus $S$ weakly tiles its complement.

The conditions in \eqref{eq:pd} connect differences of points of $S$ with cyclotomic divisibility. Nonnegativity and $h(0)=1$ imply that $h$ vanishes on $(S-S)\setminus\{0\}$. On the Fourier side, $\widehat{\one_S}(\chi)\widehat h(\chi)=0$ for every nontrivial character $\chi$, so a positive value of $\widehat h$ forces a zero of $\widehat{\one_S}$. Positive definiteness also persists when the kernel $(h(x-y))_{x,y\in G}$ is restricted to a subset. These facts provide the difference restrictions, Fourier estimates, and reductions used below.

Every tile and every spectral set pd-tiles its ambient group \cite[Lemmas 1.2 and 1.3]{KMMS}.
Kiss, Londner, Matolcsi and Somlai asked whether every set that pd-tiles a finite cyclic group also tiles it \cite[Problem 1.1]{functional}. The prime-power case was proved in \cite[Proposition 4.1]{functional}, and Kadir and Fan proved the implication in $\Z_{pq}$ \cite[Theorem 1.3]{KF}. Our first result establishes pd-flatness for every cyclic group whose order has at most two distinct prime divisors.

\begin{theorem}\label{thm:main}
Let $p,q$ be distinct primes and let $K,H\ge0$. Then $\Z_{p^Kq^H}$ is pd-flat.
\end{theorem}

During the preparation of this paper, we learned that Song and Wang \cite{SW} had proved the spectral-to-tile implication for the same family of groups. Our proof of \cref{thm:main} is independent of their work. Our theorem establishes the stronger implication from pd-tiling to tiling, and hence includes their spectral-to-tile conclusion.

\Needspace{6\baselineskip}
Our second result gives a cyclic pd-tile that is neither a tile nor a spectral set.
\begin{theorem}\label{thm:counterexample}
There is a set $A\subseteq\Z_{324000}$, with $|A|=10800$, that pd-tiles $\Z_{324000}$ but neither tiles the group nor is spectral. A pd-tiling complement can be chosen to be a nonnegative rational function. Here
\[
324000=2^5\cdot3^4\cdot5^3.
\]
\end{theorem}

Thus \cref{thm:counterexample} answers \cite[Problem 1.1]{functional} in the negative. It also gives a negative answer to the extension of (T1) to the set factor of a pd-tiling asked for in \cite[Problem 1.2]{functional}. At the orders dividing the ambient period, $A$ satisfies (T2) but fails (T1), as shown in \cref{sec:scope}.

A lonely pd-tile was previously constructed in a noncyclic finite abelian group in \cite{lonely}. That construction combines a tile that is not spectral with a spectral set that does not tile, using examples in higher-dimensional finite groups and translating selected fibers. The present construction produces a lonely pd-tile in a cyclic group with three distinct prime divisors. It starts with two tiles having a common pd-tiling complement, and proves the failure of tiling and spectrality directly through cyclotomic divisibility.

\Needspace{6\baselineskip}
For two-prime cyclic groups, pd-tiling, spectrality, and tiling coincide.
\begin{corollary}\label{cor:fuglede}
A nonempty set $S\subseteq\Z_{p^Kq^H}$ is spectral if and only if it tiles $\Z_{p^Kq^H}$, or equivalently if it pd-tiles $\Z_{p^Kq^H}$.
\end{corollary}

To describe the two-prime proof, write $m_S(X)=\sum_{s\in S}X^s$ for the mask polynomial of $S$, and $\Phi_d$ for the $d$th cyclotomic polynomial.
We take a counterexample $S$ with minimal modulus, as in the spectral setting of \cite[Section 8]{Mal}. If the support of a pd-tiling complement lies in a subgroup $U$ of prime index, we translate the intersections $S\cap(c+U)$ by $-c$. These translated sets pd-tile $U$, so minimality implies that they tile $U$. We then show that they have a common tiling complement. In the remaining case we first show that every residue class modulo $pq$ contains $|S|/(pq)$ points of $S$. We next show that every residue class modulo $q^k$ contains a point of $S$ in every residue class modulo $p$, as long as $\Phi_q,\ldots,\Phi_{q^k}$ divide $m_S$. To exclude an empty intersection of these residue classes, we combine two divisibility estimates for the counts in all $q$ classes above the same residue modulo $q^{k-1}$, keeping the residue modulo $p$ fixed. Together with the upper bound $|S|/q^k$, these estimates force all those counts to be zero, contradicting positivity at the preceding level. If $t$ is the least index for which $\Phi_{q^t}\nmid m_S$, we then prove that the digit at position $q^{t-1}$ is determined by the lower digits. Deleting this digit preserves pd-tiling and gives a counterexample in a smaller group.

For the three-prime example, we construct two tiles in $\Z_{162000}$ with a common pd-tiling complement but no common tiling complement. We place them in the two cosets of the even subgroup of $\Z_{324000}$. Extending their common pd-tiling complement by zero gives a pd-tiling of the larger group. We then prove separately that the resulting set neither tiles nor is spectral. This also shows why the common-complement conclusion used in the two-prime proof does not extend in general to three primes.

\Cref{sec:notation} gives the notation and preliminary results. Sections~\ref{sec:common}--\ref{sec:mainproof} contain the two-prime proof. \Cref{sec:construction} gives the three-prime construction, and \cref{sec:failure} proves that it neither tiles nor is spectral.

\section{Notation and preliminaries}\label{sec:notation}
We write $\Phi_d$ for the $d$th \textbf{cyclotomic polynomial} and $\varphi$ for Euler's totient function. For an element of a finite group, or a character of such a group, $\ord$ denotes its order.

For $S\subseteq\Z_N$, its \textbf{mask polynomial} is
\[
m_S(X)=\sum_{s\in S}X^s,
\]
where the elements of $S$ are represented by integers in $\{0,\ldots,N-1\}$. We also regard this polynomial as an element of $\Z[X]/(X^N-1)$. If $d\mid N$, the condition $\Phi_d\mid m_S$ does not depend on the representatives, since $\Phi_d\mid X^N-1$.

We identify a multiset with its multiplicity function. For $d\mid N$, the projection of $S$ onto $\Z_d$ is the function
\[
S_d(a)=|\{s\in S:s\equiv a\pmod d\}|,\qquad a\in\Z_d.
\]
Thus $S_d(a)$ counts points of $S$; it is not the subset of points in that residue class. We denote that subset by $S_{a\bmod d}$. The corresponding mask polynomial satisfies
\[
m_{S_d}(X)=\sum_{a=0}^{d-1}S_d(a)X^a\equiv m_S(X)\pmod{X^d-1}.
\]
More generally, the projection of a function $g:\Z_N\to\C$ onto $\Z_d$ is
\[
g_d(a)=\sum_{\substack{x\in\Z_N\\x\equiv a\ (\mathrm{mod}\ d)}}g(x).
\]
These conventions agree with the use of projected multisets and congruence classes in \cite{FKMS,KMSV,LL}.

We use unnormalized convolution and Fourier transform,
\[
(g*h)(x)=\sum_{y\in G}g(y)h(x-y),\qquad
\widehat g(\chi)=\sum_{x\in G}g(x)\overline{\chi(x)}.
\]
The inversion formula is
\[
g(x)=|G|^{-1}\sum_{\chi\in\widehat G}\widehat g(\chi)\chi(x).
\]
We write the dual group additively, so that $0\in\widehat G$ denotes the trivial character. We identify $\widehat{\widehat G}$ with $G$. Under this identification, for a function $f$ on $\widehat G$,
\[
\widehat f(x)=\sum_{\chi\in\widehat G}f(\chi)\overline{\chi(x)}.
\]
For $\Z_N$, we identify $u\in\Z_N$ with the character $x\mapsto e^{2\pi iux/N}$. For a product of cyclic groups, we use the product of these characters.

Let $\pi_d:\Z_N\to\Z_d$ be reduction modulo $d$. For a function $g$ and its projection $g_d$, we have
\[
\widehat{g_d}(\eta)=\widehat g(\eta\circ\pi_d),\qquad \eta\in\widehat{\Z_d}.
\]
In particular, if $\chi$ has order $d$ on $\Z_N$, the character sum $\sum_{s\in S}\chi(s)$ is determined by $S_d$. For a set $S\subseteq\Z_N$, cyclotomic irreducibility gives
\[
\widehat{\one_S}(\chi)=0\quad\Longleftrightarrow\quad\Phi_d\mid m_S.
\]
The same equivalence holds for an integer-valued weight function $g:\Z_N\to\Z$, with $\widehat{g}$ in place of $\widehat{\one_S}$ and $m_{g}(X)=\sum_{x=0}^{N-1}g(x)X^x$ in place of $m_S$. For a multiset, $g$ is its multiplicity function. Consequently, if one of these Fourier coefficients is zero for one character of order $d$, it is zero for every character of that order. In particular, the zero set of $\widehat{\one_S}$ is invariant under multiplication of the frequency by units modulo $N$.

\Needspace{6\baselineskip}
Averaging a pd-tiling complement over multiplication by units makes it constant on each step class.
\begin{lemma}\label{lem:average}
If $h_1$ is a pd-tiling complement of $S\subseteq\Z_N$, then so is
\[
h(x)=\frac1{\varphi(N)}\sum_{v\in\Z_N^\times}h_1(vx).
\]
For each $d\mid N$, put $R_d=\{x\in\Z_N:\gcd(x,N)=d\}$ and call $R_d$ a \textbf{step class}. The function $h$ is constant on each step class. We call a function with this property a \textbf{step function}. Moreover,
\begin{equation}\label{eq:differences}
(S-S)\cap\supp h=\{0\}.
\end{equation}
\end{lemma}
\begin{proof}
This is the cyclic averaging procedure of \cite[Section 1.3, equation (11)]{functional}; compare \cite[Section 2]{KMMS} for averaging in elementary abelian groups.
Indeed, each $h_1(v\,\cdot)$ satisfies \eqref{eq:pd}, since the zero set of $\widehat{\one_S}$ is invariant under multiplication of the frequency by units. Averaging preserves all the conditions in \eqref{eq:pd}. At a point $s\in S$ the summand $h(s-s)=1$ exhausts the convolution sum, which gives \eqref{eq:differences}.
\end{proof}

\Needspace{6\baselineskip}
The following elementary Fourier estimate bounds the total mass by the size of an auxiliary set. This is the Fourier-positivity argument underlying the linear-programming bounds in \cite[Section 2]{functional}.
\begin{lemma}\label{lem:mass}
Let $E\subseteq G$ be nonempty and $f:\widehat G\to\mathbb R$ satisfy $f,\widehat f\ge0$ and $f(0)=1$. If $\widehat{\one_E}$ vanishes on $\supp f\setminus\{0\}$, then $\sum_\chi f(\chi)\le|E|$.
\end{lemma}
\begin{proof}
Expanding $\widehat f$ and interchanging the finite sums gives
\[
\sum_{a,b\in E}\widehat f(a-b)=\sum_{\chi\in\widehat G}f(\chi)|\widehat{\one_E}(\chi)|^2=|E|^2.
\]
Indeed, every term with $\chi\ne0$ is zero, either because $f(\chi)=0$ or by the assumed vanishing of $\widehat{\one_E}(\chi)$. The term at the trivial character is $f(0)|E|^2=|E|^2$. Since $\widehat f\ge0$, retaining only the terms with $a=b$ yields
\[
|E|^2\ge|E|\widehat f(0)=|E|\sum_{\chi\in\widehat G}f(\chi).
\]
Divide by $|E|>0$.
\end{proof}

\Needspace{6\baselineskip}
A pd-tiling complement gives a dual function whose total mass equals the cardinality of the set.
\begin{lemma}\label{lem:dual}
If $S$ has a pd-tiling complement $h$, put $M=|S|$, $N=|G|$ and $f=M\widehat h/N$. Then $f(0)=1$, $\sum_\chi f(\chi)=M$, $f\ge0$, and $\widehat f(x)=Mh(-x)\ge0$. For $\chi\ne0$,
\begin{equation}\label{eq:forceddivisor}
f(\chi)>0\quad\Longrightarrow\quad\Phi_{\ord(\chi)}\mid m_S
\end{equation}
when $G=\Z_N$.
\end{lemma}
\begin{proof}
Taking Fourier transforms of $\one_S*h=\one_G$ gives
\[
\widehat{\one_S}(\chi)\widehat h(\chi)=N\one_{\{0\}}(\chi).
\]
At the trivial character this says $M\widehat h(0)=N$, hence $f(0)=1$. Fourier inversion for $h$ at the identity gives
\[
\sum_{\chi\in\widehat G}f(\chi)=\frac{M}{N}\sum_{\chi\in\widehat G}\widehat h(\chi)=Mh(0)=M.
\]
The inequalities $f\ge0$ and $\widehat f(x)=Mh(-x)\ge0$ follow from the assumptions on $h$ and the double Fourier transform formula. If $\chi\ne0$ and $f(\chi)>0$, then $\widehat h(\chi)>0$, so the displayed convolution identity forces $\widehat{\one_S}(\chi)=0$. In a cyclic group this is equivalent to the divisibility in \eqref{eq:forceddivisor}.
\end{proof}

The purpose of $f$ is to apply \cref{lem:mass}. If a nonempty auxiliary set $E\subseteq G$ satisfies $\widehat{\one_E}(\chi)=0$ for every $\chi\in\supp f\setminus\{0\}$, then
\[
|S|=\sum_\chi f(\chi)\le|E|.
\]
For the two-prime group we use the CRT identification
\[
\Z_{p^Kq^H}=\Z_{p^K}\times\Z_{q^H}.
\]
Write $[L]=\{1,\ldots,L\}$, with $[0]=\varnothing$, and set
\[
I_p(S)=\{i\in[K]:\Phi_{p^i}\mid m_S\},\qquad
I_q(S)=\{j\in[H]:\Phi_{q^j}\mid m_S\}.
\]
These are sets of exponents, so $i\in I_p(S)$ means that $\Phi_{p^i}$ divides the mask polynomial $m_S$, and similarly for $I_q(S)$.

\Needspace{6\baselineskip}
A prime-power cyclotomic divisor is equivalent to equality of the projected multiplicities above each residue at the preceding level.
\begin{lemma}\label{lem:pure}
Let $S\subseteq\Z_{p^Kq^H}$ and $1\le j\le H$. The divisibility $\Phi_{q^j}\mid m_S$ holds if and only if, for each $\beta\in\Z_{q^{j-1}}$, the numbers
\[
S_{q^j}(\beta+vq^{j-1}),\qquad 0\le v<q,
\]
are equal. Thus the multiplicity function $S_{q^j}$ is constant on each coset of the subgroup $q^{j-1}\Z_{q^j}$ of order $q$. The corresponding assertion holds with $p$ in place of $q$. In particular,
\begin{equation}\label{eq:pureproduct}
p^{|I_p(S)|}q^{|I_q(S)|}\mid|S|.
\end{equation}
If $[b]\subseteq I_q(S)$, then $S_{q^k}(v)=|S|/q^k$ for every $v\in\Z_{q^k}$ and $0\le k\le b$.
\end{lemma}
\begin{proof}
For the integer-weight statements, see \cite[Proposition 3.2 and Lemma 5.2(b)]{KMSV}. We include the coefficient argument because we will also use it for complex weights. Since $\Phi_{q^j}\mid X^{q^j}-1$, it divides $m_S$ if and only if it divides $m_{S_{q^j}}$. This projected polynomial has degree less than $q^j$, and
\[
\Phi_{q^j}(X)=\sum_{v=0}^{q-1}X^{vq^{j-1}}.
\]
Thus divisibility is equivalent to writing $m_{S_{q^j}}=\Phi_{q^j}R$ with $\deg R<q^{j-1}$. Comparing coefficients gives the asserted equalities at $\beta+vq^{j-1}$. This coefficient argument also applies to complex weights, with polynomial divisibility taken over $\C$.

The distinct monic cyclotomic factors indexed by $I_p(S)$ and $I_q(S)$ have a product dividing $m_S$ in $\Z[X]$. Evaluating at $X=1$, and using $\Phi_{p^i}(1)=p$ and $\Phi_{q^j}(1)=q$, gives \eqref{eq:pureproduct}. Finally, if $1\le k\le b$, then
\[
\prod_{j=1}^k\Phi_{q^j}(X)=1+X+\cdots+X^{q^k-1}
\]
divides $m_{S_{q^k}}$. Since the latter has degree less than $q^k$, all its coefficients are equal. Their sum is $|S|$, so each is $|S|/q^k$. The case $k=0$ is immediate.
\end{proof}

\Needspace{6\baselineskip}
For mixed orders, we use the two-dimensional cube rule, introduced for spectral sets in \cite[Proposition 3.5]{KMSV}. Its general cuboid formulation is given in \cite[Proposition 5.5]{LL}.
\begin{lemma}\label{lem:cuboid}
Let $S\subseteq\Z_{p^Kq^H}$, let $i\in[K]$, $j\in[H]$, and put $d=p^iq^j$. Under the CRT identification $\Z_d=\Z_{p^i}\times\Z_{q^j}$, the value $S_d(x,y)$ is the number of points of $S$ whose two coordinates reduce to $x$ modulo $p^i$ and $y$ modulo $q^j$. Fix representatives $0\le a<p^{i-1}$ and $0\le b<q^{j-1}$, and form the array
\[
n_{u,v}=S_d(a+up^{i-1},b+vq^{j-1}),\qquad 0\le u<p,\quad0\le v<q.
\]
The integer $u$ indexes the rows, and $v$ indexes the columns. Then $\Phi_d\mid m_S$ if and only if, for every choice of $a,b$ and every $0\le u,u'<p$, $0\le v,v'<q$,
\begin{equation}\label{eq:cuboid}
n_{u,v}-n_{u',v}-n_{u,v'}+n_{u',v'}=0.
\end{equation}
Here $u,u'$ select any two rows, and $v,v'$ select any two columns. In particular, the difference between two rows is independent of the column. If a column is zero, each column is constant down its rows. If only one row has a positive entry, that row is constant across the columns. If the column sums are equal, every row is constant across the columns.
\end{lemma}
\begin{proof}
The equivalence is the two-prime case of the cuboid criterion in \cite[Proposition 2.2]{KLMS} and \cite[Proposition 5.5]{LL}, applied to the projected multiset $S_d$. The relevant four vertices are precisely the four entries in \eqref{eq:cuboid}.

The consequences for rows and columns follow directly from that identity. Indeed,
\[
n_{u,v}-n_{u',v}=n_{u,v'}-n_{u',v'}.
\]
If column $v'$ is zero, the right-hand side is zero. If all rows except row $u$ are zero, take any other row $u'$ to obtain $n_{u,v}=n_{u,v'}$. Finally, taking $u'=0$ and summing over $u$ gives
\[
\sum_{u=0}^{p-1}(n_{u,v}-n_{u,v'})=p(n_{0,v}-n_{0,v'}).
\]
Equal column sums therefore imply $n_{0,v}=n_{0,v'}$, and then the same holds in every row.
\end{proof}

We will also use \eqref{eq:differences} in these coordinates. For nonzero $x\in\Z_{p^K}$, let $v_p(x)$ be the largest $d<K$ for which $x\in p^d\Z_{p^K}$; set $v_p(0)=K$. Define $v_q$ on $\Z_{q^H}$ in the same way, with $v_q(0)=H$. Suppose a step-function complement $h$ is positive at points satisfying $v_p(x)=i-1$ and $v_q(y)=j-1$. If two positive entries $n_{u,v}$ and $n_{u',v'}$ have $u\ne u'$ and $v\ne v'$, points of $S$ counted by these entries have a difference with exactly those valuations. This contradicts \eqref{eq:differences}. Hence all positive entries are contained in one row or one column. To see this, if two positive entries lie in different columns, they must lie in the same row; an entry in another row would have a forbidden difference with one of them.

\par\begingroup
We use the Coven--Meyerowitz conditions \cite{CM} relative to the ambient period $N$, including their weighted formulation in \cite[Section 1.1]{functional}. For a nonzero nonnegative function $g:\Z_N\to\mathbb R$, put
\[
m_g(X)=\sum_{x=0}^{N-1}g(x)X^x,\qquad
J_\ell(g)=\{j\in\{1,\ldots,v_\ell(N)\}:\Phi_{\ell^j}\mid m_g\}
\quad(\ell\mid N\text{ prime}).
\]
For real weights, $\Phi_d\mid m_g$ means vanishing at every primitive $d$th root of unity, equivalently divisibility in $\mathbb R[X]$. Condition (T1) is
\[
m_g(1)=\prod_{\substack{\ell\mid N\\\ell\ \mathrm{prime}}}\ell^{|J_\ell(g)|}.
\]
Condition (T2) requires $\Phi_{\ell_1^{j_1}\cdots\ell_s^{j_s}}\mid m_g$ whenever the primes $\ell_1,\ldots,\ell_s$ are distinct and $j_a\in J_{\ell_a}(g)$ for every $a$. All orders considered divide $N$. In a pd-tiling $\one_S*h=\one_G$, these conditions can be tested separately for $g=\one_S$ and $g=h$; they are not assumptions in the definition of pd-tiling.

\Needspace{8\baselineskip}
For a set in a two-prime cyclic group, the conditions take the following form and give a complement by choosing the omitted digits \cite[Theorems A, B1 and B2]{CM}.
\par\endgroup
\begin{lemma}\label{lem:CM}
For a prime $\ell$, an integer $L\ge0$, and $J\subseteq[L]$, put
\[
D_\ell(J)=\left\{\sum_{i\in J}e_i\ell^{i-1}:0\le e_i<\ell\right\}\subseteq\Z_{\ell^L}.
\]
In particular, $D_\ell(\varnothing)=\{0\}$. In $\Z_{p^Kq^H}$, a nonempty set $S$ tiles if and only if
\begin{align}
|S|&=p^{|I_p(S)|}q^{|I_q(S)|},\tag{T1}\label{eq:T1}\\
\Phi_{p^iq^j}&\mid m_S\qquad(i\in I_p(S),\ j\in I_q(S)).\tag{T2}\label{eq:T2}
\end{align}
In this case a tiling complement is
\begin{equation}\label{eq:digits}
D_p([K]\setminus I_p(S))\times D_q([H]\setminus I_q(S)).
\end{equation}
\end{lemma}
\begin{proof}
The criterion is the finite cyclic form of \cite[Theorems A, B1 and B2]{CM}. For necessity, a tiling of $\Z_N$, where $N=p^Kq^H$, gives an integer tiling by taking representatives and repeating the complement with period $N$. Moreover, $|S|\mid N$, so the two-prime hypothesis of Theorem B2 applies. By \cite[Lemma 2.1(2)]{CM}, every prime-power cyclotomic divisor of $m_S$ has order dividing $N$. Thus the prime-power factors in the integer formulation are exactly those indexed by $I_p(S)$ and $I_q(S)$, as required for the displayed finite-group conditions.

We verify the stated complement in the given CRT coordinates. The base-$\ell$ expansion gives
\[
|D_\ell(J)|=\ell^{|J|},\qquad m_{D_\ell(J)}(X)=\prod_{i\in J}\Phi_{\ell^i}(X).
\]
Consequently, if $\eta$ is a character of order $\ell^i$ with $i\in J$, then $\widehat{\one_{D_\ell(J)}}(\eta)=0$.

Let $T$ be the set in \eqref{eq:digits}. Write a character of the product group as $\chi=(\chi_p,\chi_q)$, with $\ord(\chi_p)=p^i$ and $\ord(\chi_q)=q^j$; an exponent zero means that the corresponding character is trivial. The Fourier transform of $\one_T$ factors into the two coordinate transforms. Hence $\widehat{\one_T}(\chi)=0$ if $i>0$ and $i\notin I_p(S)$, or if $j>0$ and $j\notin I_q(S)$. For every remaining nontrivial character, $\widehat{\one_S}(\chi)=0$ by the definitions of $I_p(S),I_q(S)$ in the pure cases, and by (T2) in the mixed case. Thus
\[
\widehat{\one_S}(\chi)\widehat{\one_T}(\chi)=0\qquad(\chi\ne0).
\]
By (T1), $|S||T|=N$. Fourier inversion now gives $\one_S*\one_T=\one_G$, which is exactly $S\oplus T=G$.
\end{proof}

\section{Common tiling complements}\label{sec:common}
Fallon, Kiss, Mayeli and Somlai \cite[Lemma 3.6]{FKMS} obtain a common tiling complement for sets sharing a spectrum, provided that this spectrum tiles the ambient cyclic group. For the pd-tiling version below we start with tiles sharing a pd-tiling complement.

For a tile $S\subseteq\Z_{p^Kq^H}$, the bound of Kiss, \L aba, Marshall and Somlai \cite[Theorem 9.4]{KLMS} gives
\begin{equation}\label{eq:supported}
\Phi_{p^iq^j}\mid m_S\quad\Longrightarrow\quad
\Phi_{p^i}\mid m_S\ \text{or}\ \Phi_{q^j}\mid m_S,
\qquad 1\le i\le K,\quad1\le j\le H.
\end{equation}
Indeed, $S$ satisfies both (T1) and (T2), since it is already known to tile. Suppose $\Phi_{p^iq^j}\mid m_S$ but neither $\Phi_{p^i}$ nor $\Phi_{q^j}$ divides $m_S$. These assumptions, together with (T2), allow us to apply the cited theorem and obtain
\[
|S|>p^{|I_p(S)|}q^{|I_q(S)|}.
\]
This contradicts the equality in (T1). Thus at least one of the two pure factors must divide $m_S$. We use this conclusion only for sets already known to tile.

\Needspace{6\baselineskip}
The common pd-tiling complement forces the same pure cyclotomic divisors for all the tiles, and hence supplies a common tiling complement.
\begin{lemma}\label{thm:common}
Let $F_1,\ldots,F_r$ be tiles of $\Z_{p^Kq^H}$ with a common pd-tiling complement. Then $I_p(F_t)$ and $I_q(F_t)$ are independent of $t$, and \eqref{eq:digits} gives a common tiling complement. This includes the cases $K=0$ or $H=0$.
\end{lemma}
\begin{proof}
Put $N=p^Kq^H$, and let $h$ be their common pd-tiling complement. Summing $\one_{F_t}*h=\one_G$ over $G$ gives
\[
|F_t|\sum_{x\in G}h(x)=N.
\]
Thus all $F_t$ have the same cardinality $m$. Since they tile $G$, we have $m\mid N$ and may write $m=p^aq^b$. By (T1),
\[
|I_p(F_t)|=a,\qquad |I_q(F_t)|=b
\]
for every $t$. The single function $f=m\widehat h/N$ satisfies the conclusions of \cref{lem:dual} for every $F_t$, including $\sum_\chi f(\chi)=m$.

Choose any two members of the family and, after relabelling, denote them by $F_1,F_2$. For $s=1,2$, put
\[
I_s=I_p(F_s)=\{i\in[K]:\Phi_{p^i}\mid m_{F_s}\},\qquad
J_s=I_q(F_s)=\{j\in[H]:\Phi_{q^j}\mid m_{F_s}\}.
\]
If $\chi\in\supp f\setminus\{0\}$ has order $p^iq^j$ with $i,j>0$, then \cref{lem:dual} and \eqref{eq:supported} give
\[
(i\in I_1\ \text{or}\ j\in J_1),\qquad
(i\in I_2\ \text{or}\ j\in J_2).
\]
Consequently,
\[
i\in I_1\cup I_2\ \text{or}\ j\in J_1\cap J_2,\qquad
i\in I_1\cap I_2\ \text{or}\ j\in J_1\cup J_2.
\]
For the first implication, if $i$ is outside the union, the preceding two conditions force $j$ into both $J_1$ and $J_2$. For the second, if $j$ is outside the union, they force $i$ into both $I_1$ and $I_2$. For a pure order $p^i$, \cref{lem:dual} directly gives $i\in I_1\cap I_2$; for a pure order $q^j$, it gives $j\in J_1\cap J_2$.

Define the two auxiliary sets
\[
E_1=D_p(I_1\cup I_2)\times D_q(J_1\cap J_2),\qquad
E_2=D_p(I_1\cap I_2)\times D_q(J_1\cup J_2).
\]
The preceding alternatives and the digit-factor calculation in \cref{lem:CM} show that
\[
\widehat{\one_{E_s}}(\chi)=0\qquad(s=1,2,\ \chi\in\supp f\setminus\{0\}).
\]
Indeed, at least one coordinate Fourier factor is zero in each case. Applying \cref{lem:mass} to $E_1$ and $E_2$ yields
\[
m\le p^{|I_1\cup I_2|}q^{|J_1\cap J_2|},\qquad
m\le p^{|I_1\cap I_2|}q^{|J_1\cup J_2|}.
\]
Set $\rho=a-|I_1\cap I_2|$ and $\sigma=b-|J_1\cap J_2|$. These are nonnegative integers, and the corresponding union sizes are $a+\rho$ and $b+\sigma$. Since $m=p^aq^b$, the two inequalities become
\[
p^aq^b\le p^{a+\rho}q^{b-\sigma},\qquad
p^aq^b\le p^{a-\rho}q^{b+\sigma}.
\]
They give $q^\sigma\le p^\rho\le q^\sigma$. Because $p,q$ are distinct primes, equality is possible only when $\rho=\sigma=0$. Thus $I_1=I_2$ and $J_1=J_2$.

Since the pair was arbitrary, write $I=I_p(F_t)$ and $J=I_q(F_t)$ for the common index sets. Now put
\[
T=D_p([K]\setminus I)\times D_q([H]\setminus J).
\]
Every $F_t$ satisfies (T1) and (T2), so \cref{lem:CM} gives $F_t\oplus T=G$ for this same set $T$. The auxiliary sets $E_1,E_2$ were used only for the cardinality bounds; $T$ is the common tiling complement.
\end{proof}

\Needspace{6\baselineskip}
\section{Reduction to a smaller modulus}\label{sec:reduction}
The prime-power case of pd-flatness is \cite[Proposition 4.1]{functional}. We recall it with a proof using the Fourier estimate above.
\begin{lemma}\label{lem:primepower}
For every prime $p$ and $L\ge0$, the group $\Z_{p^L}$ is pd-flat.
\end{lemma}
\begin{proof}
The case $L=0$ is immediate, since the group has one element. Let $L\ge1$, let $F$ pd-tile $\Z_{p^L}$, and choose a pd-tiling complement $h$ of $F$. Put
\[
J=\{i\in[L]:\Phi_{p^i}\mid m_F\},\qquad
f(\chi)=\frac{|F|}{p^L}\widehat h(\chi),\quad \chi\in\widehat{\Z_{p^L}}.
\]
By \cref{lem:dual}, $f(0)=1$, $f,\widehat f\ge0$, and $\sum_\chi f(\chi)=|F|$.

For any $\chi\in\supp f\setminus\{0\}$, write $\ord(\chi)=p^i$. Then \cref{lem:dual} gives $\Phi_{p^i}\mid m_F$, so $i\in J$. Since
\[
m_{D_p(J)}(X)=\prod_{j\in J}\Phi_{p^j}(X),
\]
we have $\Phi_{p^i}\mid m_{D_p(J)}$, and hence
\[
\widehat{\one_{D_p(J)}}(\chi)=0\qquad\text{for every }\chi\in\supp f\setminus\{0\}.
\]
Thus \cref{lem:mass} applies to $D_p(J)$ and gives
\[
|F|=\sum_\chi f(\chi)\le|D_p(J)|=p^{|J|}.
\]
On the other hand, the product of the distinct monic factors $\Phi_{p^i}$, $i\in J$, divides $m_F$ in $\Z[X]$. Evaluating at $1$ gives $p^{|J|}\mid|F|$. Since $F$ is nonempty, $|F|\ge p^{|J|}$, and therefore $|F|=p^{|J|}$.

The tiling complement can now be written explicitly as
\[
T=D_p([L]\setminus J).
\]
For a nontrivial character of order $p^i$, the Fourier coefficient of $\one_F$ is zero if $i\in J$, and that of $\one_T$ is zero if $i\notin J$. Moreover, $|F||T|=p^L$. Fourier inversion gives $\one_F*\one_T=\one_{\Z_{p^L}}$, so $F\oplus T=\Z_{p^L}$.
\end{proof}

\Needspace{6\baselineskip}
If a pd-tiling complement is supported in a subgroup, the intersections with its cosets pd-tile that subgroup with the same complement. Compare the subgroup reduction for tilings in \cite[Section 6.1]{LL}.
\begin{lemma}\label{lem:fibers}
Let $U\le G$ and let $h$ be a pd-tiling complement of $S$ with $\supp h\subseteq U$. For every coset $c+U$, the translated intersection
\[
F_c=(S\cap(c+U))-c
\]
pd-tiles $U$ with the same complement $h|_U$. In particular $|F_c|=|S|/[G:U]$. If all $F_c$ have a common tiling complement $T\subseteq U$, then $S\oplus T=G$.
\end{lemma}
\begin{proof}
The function $h|_U$ is nonnegative and equals $1$ at the identity. It is positive definite because its matrix $(h(u-v))_{u,v\in U}$ is a principal submatrix of the positive semidefinite matrix $(h(x-y))_{x,y\in G}$. Thus its Fourier transform on $U$ is nonnegative.

For $x\in U$, the condition $\supp h\subseteq U$ gives
\[
1=(\one_S*h)(c+x)=\sum_{s\in S\cap(c+U)}h(c+x-s)=(\one_{F_c}*(h|_U))(x).
\]
Hence every $F_c$ is nonempty and pd-tiles $U$ with complement $h|_U$. Summing this identity and the original pd-tiling identity gives
\[
|F_c|\sum_{u\in U}h(u)=|U|,\qquad |S|\sum_{u\in U}h(u)=|G|.
\]
Their ratio is $|F_c|=|S|/[G:U]$.

If $T\subseteq U$ is a tiling complement for every $F_c$, then $\one_{F_c}*\one_T=\one_U$. Repeating the preceding calculation with $\one_T$ in place of $h|_U$ gives $\one_S*\one_T=\one_G$, so $S\oplus T=G$.
\end{proof}

Put $N=p^Kq^H$. For $K,H\ge1$, write $U_p=p\Z_N$ and $U_q=q\Z_N$. We call $S$ \textbf{primitive} if it is contained in no coset of a proper subgroup of $\Z_N$.

\Needspace{6\baselineskip}
For a counterexample at a minimal modulus, the next lemma forces primitivity and the two bottom divisors $\Phi_p$ and $\Phi_q$.
\begin{lemma}\label{lem:descent}
Suppose $S$ pd-tiles $\Z_{p^Kq^H}$ and does not tile it. If $S$ is not primitive, or if $\Phi_p\nmid m_S$ or $\Phi_q\nmid m_S$, then there is a pd-tile that is not a tile in $\Z_{N/p}$ or $\Z_{N/q}$.

More precisely, if $S$ is primitive and $\Phi_q\nmid m_S$, every step-function pd-tiling complement of $S$ is supported in $U_p$. The assertion with $p$ and $q$ interchanged also holds.
\end{lemma}
\begin{proof}
Let $h$ be a step-function pd-tiling complement of $S$; such a complement exists by \cref{lem:average}. If $S$ is not primitive, translate it into $U_p$ or $U_q$, say $U$. Restricting the pd-tiling equation to $U$ gives $\one_S*(h|_U)=\one_U$. The restriction $h|_U$ is positive definite as in \cref{lem:fibers}, so $S$ pd-tiles $U$. If $S\oplus T=U$, adding a system of coset representatives of $U$ to $T$ would give a tiling complement for $S$ in $G$. Thus $S$ pd-tiles $U$ but does not tile $U$.

Suppose $S$ is primitive. Then $S-S$ contains a unit. Indeed, after translating $S$ to contain zero, either $S$ contains a unit or $S\subseteq U_p\cup U_q$. In the latter case, primitivity gives a point in $U_p\setminus U_q$ and one in $U_q\setminus U_p$, whose difference is a unit. For a step-function complement $h$, \eqref{eq:differences} implies $\supp h\subseteq U_p\cup U_q$.

Project $h$ onto $\Z_p\times\Z_q$ by setting
\[
h_{pq}(u,v)=\sum_{\substack{x\equiv u\ (\mathrm{mod}\ p)\\y\equiv v\ (\mathrm{mod}\ q)}}h(x,y),
\qquad (u,v)\in\Z_p\times\Z_q.
\]
Here $x\in\Z_{p^K}$ and $y\in\Z_{q^H}$ in the sum. In the Fourier notation
\[
\widehat{h_{pq}}(r,s)=\sum_{u\in\Z_p}\sum_{v\in\Z_q}h_{pq}(u,v)e^{-2\pi i(ru/p+sv/q)},
\]
projection preserves the nonnegativity of the Fourier coefficients. Unit invariance of $h$ gives constants $a,b,c\ge0$ such that $h_{pq}(0,0)=a$, $h_{pq}(u,0)=b$ for $u\ne0$, and $h_{pq}(0,v)=c$ for $v\ne0$. Since $\supp h\subseteq U_p\cup U_q$, we have $h_{pq}(u,v)=0$ when both $u$ and $v$ are nonzero. Therefore
\[
\widehat{h_{pq}}(1,1)=a-b-c\ge0.
\]
If $\Phi_q\nmid m_S$, then $\widehat{\one_S}$ is nonzero at the lifted character corresponding to $(0,1)$. The Fourier transform of \eqref{eq:pd} consequently forces
\[
\widehat{h_{pq}}(0,1)=a+(p-1)b-c=0.
\]
Subtracting gives $-pb\ge0$. Since $b\ge0$, it follows that $b=0$. Now $h_{pq}(u,v)=0$ whenever $u\ne0$. Each such value of $h_{pq}$ is a sum of nonnegative values of $h$, so $h(x,y)=0$ whenever $p\nmid x$. This proves $\supp h\subseteq U_p$.

By \cref{lem:fibers}, the translated intersections with the $U_p$-cosets pd-tile $U_p$ with the same complement. If they all tiled, \cref{thm:common} would give a common tiling complement, and $S$ would tile $\Z_N$. Hence one of the intersections is a counterexample in $U_p$. The other case follows by symmetry.
\end{proof}

\Needspace{6\baselineskip}
If a base-$q$ digit is determined by the preceding digits, deleting it preserves pd-tiling and the tiling property. The transfer of cyclotomic divisibility is related to the truncation procedure in \cite[Section 4]{KLMS}; here we also transfer the positive-definite kernel.
\begin{lemma}\label{lem:delete}
Let $K\ge1$, $H\ge2$ and $1\le t\le H$. Suppose $S\subseteq G=\Z_{p^K}\times\Z_{q^H}$ is nonempty and that for each $r\bmod q^{t-1}$ there is a digit $c_r\in\{0,\ldots,q-1\}$ with
\[
(x,y)\in S,\quad y\equiv r\pmod{q^{t-1}}
\quad\Longrightarrow\quad y\equiv r+c_rq^{t-1}\pmod{q^t}.
\]
For a residue $r$ that occurs among points of $S$, the digit $c_r$ is unique; for an unoccupied residue we fix $c_r=0$. Delete this digit in every point of $S$, obtaining $S'\subseteq G'=\Z_{p^K}\times\Z_{q^{H-1}}$. Then $|S'|=|S|$, $S$ tiles $G$ if and only if $S'$ tiles $G'$, and $S'$ pd-tiles $G'$ whenever $S$ pd-tiles $G$.
\end{lemma}
\begin{proof}
For $0\le r<q^{t-1}$, the insertion map is
\begin{equation}\label{eq:insert}
\iota(x,r+q^{t-1}z)=(x,r+c_rq^{t-1}+q^tz),\qquad0\le z<q^{H-t}.
\end{equation}
It is injective from $G'$ to $G$ and maps $S'$ onto $S$. In particular, $|S'|=|S|$. Write $\iota_q$ for its map on the second coordinate.

For $0\le b\le H$ with $b\ne t$, put $\theta(b)=b$ if $b<t$ and $\theta(b)=b-1$ if $b>t$. We claim that, for $0\le a\le K$, $0\le b\le H$, $b\ne t$, and $(a,b)\ne(0,0)$,
\begin{equation}\label{eq:zerotransfer}
\Phi_{p^aq^b}\mid m_S\quad\Longleftrightarrow\quad
\Phi_{p^aq^{\theta(b)}}\mid m_{S'}.
\end{equation}
For a first-coordinate frequency $u\in\Z_{p^K}$ of order $p^a$, define
\[
g_u(y)=\sum_{\substack{x\in\Z_{p^K}\\(x,y)\in S}}e^{-2\pi iux/p^K},\qquad y\in\Z_{q^H}.
\]
Define $g'_u$ in the same way from $S'$. Then
\[
\widehat{g_u}(v)=\widehat{\one_S}(u,v),\qquad
\widehat{g'_u}(v')=\widehat{\one_{S'}}(u,v').
\]
Thus the left-hand divisibility in \eqref{eq:zerotransfer} means that $\widehat{g_u}(v)=0$ for every $u$ of order $p^a$ and every $v$ of order $q^b$.

For $b\ge1$, vanishing at every such second-coordinate frequency is equivalent, by the complex-weight version of \cref{lem:pure}, to equality of the $q$ projected weights on the residues modulo $q^b$ lying above each fixed residue modulo $q^{b-1}$. For $b<t$, deleting the digit leaves these projected weights unchanged. For $b>t$, the residues modulo $q^{b-1}$ whose $q^{t-1}$ digit equals the prescribed $c_r$ correspond to residues modulo $q^{b-2}$ after deletion. The lists of their $q$ refinement weights are identical. All weights in the other residues are zero. Hence the same equal-weight condition holds before deletion at level $b$ if and only if it holds after deletion at level $b-1$. For $b=0$, the condition concerns the total weight $\sum_y g_u(y)$, which is unchanged because the first coordinate is unchanged. These statements hold for every $u$ of order $p^a$ and prove \eqref{eq:zerotransfer}.

In each coset of $q^{t-1}\Z_{q^t}$, at most one residue has positive multiplicity under $S_{q^t}$. Since $S$ is nonempty, the multiplicities cannot be constant on every such coset. Thus \cref{lem:pure} gives $\Phi_{q^t}\nmid m_S$. Equation \eqref{eq:zerotransfer} preserves the numbers of pure cyclotomic factors, with the indicated change of the $q$-index. It also preserves all mixed factors required by (T2); no such requirement uses $b=t$, because $t\notin I_q(S)$. Together with $|S'|=|S|$, this shows that (T1) and (T2) hold for $S$ if and only if they hold for $S'$. The equivalence of the two tiling assertions follows from \cref{lem:CM}.

Take a step-function pd-tiling complement $h$ of $S$. If $y\ne y'$ in $\Z_{q^{H-1}}$, then the $q$-valuation of $\iota_q(y)-\iota_q(y')$ equals $v_q(y-y')$ when this is less than $t-1$, and equals $v_q(y-y')+1$ otherwise. In the first case the lower residues differ, and in the second case the equal lower residues and inserted digits cancel in \eqref{eq:insert}. Equal coordinates remain equal. The first coordinate is unchanged.

The value $h(\iota(z)-\iota(w))$ depends only on $z-w$ because the preceding valuation calculation determines the step class of $\iota(z)-\iota(w)$ from $z-w$, and $h$ is constant on each step class. We may therefore define a function $h':G'\to\mathbb R$ by
\[
h'(z-w)=h(\iota(z)-\iota(w)),\qquad z,w\in G'.
\]
This function is nonnegative and $h'(0)=1$. Moreover,
\[
\bigl(h'(z-w)\bigr)_{z,w\in G'}=\bigl(h(\iota(z)-\iota(w))\bigr)_{z,w\in G'}
\]
is a principal submatrix of the positive semidefinite matrix associated with $h$. Hence $h'$ is positive definite and $\widehat{h'}\ge0$. Finally,
\[
(\one_{S'}*h')(z)=\sum_{s'\in S'}h(\iota(z)-\iota(s'))=1
\]
by the pd-tiling equation for $S$ at $\iota(z)$.
\end{proof}

\Needspace{6\baselineskip}
\section{The support of the complement and the projection onto \texorpdfstring{$\Z_{pq}$}{Zpq}}\label{sec:support}
The support of a step-function pd-tiling complement outside $U_p$ is determined by the missing pure $q$-divisors up to a final index. At that index a mixed divisor is forced.
\begin{theorem}\label{thm:offaxis}
Let $K,H\ge1$, let $S\subseteq G=\Z_{p^K}\times\Z_{q^H}$, and let $h:G\to\mathbb R$ be a step-function pd-tiling complement of $S$. Suppose $\Phi_p\mid m_S$. For $y\in\Z_{q^H}$ put
\[
\beta(y)=\sum_{\substack{x\in\Z_{p^K}\\x\equiv1\ (\mathrm{mod}\ p)}}h(x,y),\qquad
b_d=\beta(q^d)\quad(0\le d<H),\qquad b_H=\beta(0).
\]
Then $b_H=0$, and $b_{t-1}=0$ whenever $t\in[H]$ and $\Phi_{q^t}\mid m_S$. If $\supp h\not\subseteq U_p$, there is $T_q\in[H]\setminus I_q(S)$ such that
\begin{equation}\label{eq:ordered}
b_{t-1}>0\quad\Longleftrightarrow\quad t\le T_q\ \text{and}\ \Phi_{q^t}\nmid m_S
\qquad(t\in[H]).
\end{equation}
At the last such index, $\Phi_{pq^{T_q}}\mid m_S$.
\end{theorem}
\begin{proof}
Let $\widetilde h$ be the projection of $h$ onto $\Z_p\times\Z_{q^H}$, defined by
\[
\widetilde h(u,y)=\sum_{\substack{x\in\Z_{p^K}\\x\equiv u\ (\mathrm{mod}\ p)}}h(x,y).
\]
Write $\alpha(y)=\widetilde h(0,y)$. Unit invariance gives $\widetilde h(u,y)=\beta(y)$ for every $u\ne0$, and $\beta(y)=p^{K-1}h(x,y)$ whenever $p\nmid x$. For $1\le t\le H$ put
\[
B_t=\widehat\beta(q^{H-t})=\sum_{y\in\Z_{q^H}}\beta(y)e^{-2\pi iy/q^t}.
\]
The frequency $q^{H-t}$ represents a character of order $q^t$. Summing over the $q$-valuation classes in this last sum gives
\begin{equation}\label{eq:Bt}
B_t=b_H+\sum_{d=t}^{H-1}(q-1)q^{H-d-1}b_d-q^{H-t}b_{t-1}.
\end{equation}
The Fourier coefficients of $\widetilde h$ are the coefficients of $h$ at the corresponding pullback characters, so they are nonnegative. If $\Phi_{q^t}\nmid m_S$, the Fourier coefficient of $\one_S$ at the character pulled back from $(0,q^{H-t})$ is nonzero. The Fourier form of \eqref{eq:pd} therefore gives
\[
\widehat{\widetilde h}(0,q^{H-t})=\widehat\alpha(q^{H-t})+(p-1)B_t=0.
\]
For each $u\in\Z_p\setminus\{0\}$ we then have
\[
\widehat{\widetilde h}(u,q^{H-t})=\widehat\alpha(q^{H-t})-B_t=-pB_t\ge0.
\]
Thus $B_t\le0$. By \eqref{eq:Bt}, if $b_d>0$ for some $t\le d\le H$, then $b_{t-1}>0$.

We now apply \eqref{eq:differences} to intersections of $S$ with residue classes modulo successive powers of $q$. If $0\le d<H$, $b_d>0$, and $S_{r\bmod q^d}$ contains points in two distinct residue classes modulo $p$, then all points of $S_{r\bmod q^d}$ lie in one residue class modulo $q^{d+1}$. This follows from the observation after \cref{lem:cuboid}, applied to the counts modulo $p$ and $q^{d+1}$ within the fixed class $r\bmod q^d$. If $b_H>0$, the points of $S$ with any fixed second coordinate all lie in one residue class modulo $p$.

Write $M=|S|$. Suppose $b_{j-1}>0$ for some $j\in I_q(S)$. Starting with $S$, successively partition each current subset by its second-coordinate residue until that subset lies in one residue class modulo $p$. Until it stops, each part is the full intersection of $S$ with a residue class modulo a power of $q$. A refinement to modulus $q^t$ with $t\in I_q(S)$ produces $q$ nonempty subsets of equal size, each having one $q$-th of the parent's cardinality. For $t<j$ outside $I_q(S)$, positivity of $b_{j-1}$ forces $b_{t-1}>0$, so only one of the $q$ subsets is nonempty and its cardinality is unchanged. Consequently, a nonempty intersection reached at modulus $q^d$ has cardinality
\begin{equation}\label{eq:qmass}
M/q^{a_d},\qquad a_d=|I_q(S)\cap[d]|.
\end{equation}
Every branch must stop by $d=j-1$. Otherwise a nonempty intersection with a class modulo $q^{j-1}$ would still contain points in two $p$-residue classes. Positivity of $b_{j-1}$ would place all its points in one class modulo $q^j$, whereas $\Phi_{q^j}\mid m_S$ requires its $q$ subsets modulo $q^j$ to have equal, positive cardinalities. The resulting parts therefore have cardinalities divisible by $M/q^{a_{j-1}}$. Each residue class modulo $p$ contains exactly $M/p$ points of $S$, so $M/q^{a_{j-1}}$ divides $M/p$. This is impossible because the quotient would be $q^{a_{j-1}}/p$, which is not an integer. If $b_H>0$, the same construction stops by $d=H$ and gives the equally impossible divisibility $M/q^{a_H}\mid M/p$. Thus $b_H=0$, and $b_{t-1}>0$ can occur only when $\Phi_{q^t}\nmid m_S$.

If $\supp h\not\subseteq U_p$, some $b_{t-1}$ is positive. Choose the largest such $t$ and denote it by $T_q$. Formula \eqref{eq:Bt} gives \eqref{eq:ordered} and
\[
B_{T_q}=-q^{H-T_q}b_{T_q-1}<0,\qquad
\widehat{\widetilde h}(1,q^{H-T_q})=-pB_{T_q}>0.
\]
The latter character pulls back to a character of $G$ of order $pq^{T_q}$. The Fourier form of \eqref{eq:pd} forces the Fourier coefficient of $\one_S$ there to vanish. Hence $\Phi_{pq^{T_q}}\mid m_S$.
\end{proof}

\Needspace{6\baselineskip}
Applying the preceding theorem in both directions produces mixed divisors at missing pure levels in each coordinate.
\begin{corollary}\label{cor:escape}
Let $h$ be a step-function pd-tiling complement of $S$. Suppose $\Phi_p\Phi_q\mid m_S$ and $\supp h$ is contained in neither $U_p$ nor $U_q$. Then $K,H\ge2$ and there are $T_p\in[K]\setminus I_p(S)$, $T_q\in[H]\setminus I_q(S)$ such that $\Phi_{p^{T_p}q}\Phi_{pq^{T_q}}\mid m_S$.
\end{corollary}
\begin{proof}
Apply \cref{thm:offaxis} in both directions to the same complement. Since $\Phi_p\Phi_q\mid m_S$, neither $T_p$ nor $T_q$ can equal $1$. Thus $T_p,T_q\ge2$, which also gives $K,H\ge2$.
\end{proof}

\Needspace{6\baselineskip}
The two mixed divisors force equal multiplicities in the projection onto $\Z_{pq}$.
\begin{lemma}\label{lem:joint}
Under the assumptions of \cref{cor:escape}, if $p<q$, then
\[
S_{pq}(u,v)=\frac{|S|}{pq}\qquad(u\in\Z_p,\ v\in\Z_q).
\]
In particular $\Phi_{pq}\mid m_S$.
\end{lemma}
\begin{proof}
Choose $T_p,T_q$ as in \cref{cor:escape}, and write $M=|S|$, $a=|I_p(S)\cap[T_p-1]|$, and $b=|I_q(S)\cap[T_q-1]|$. We have $a,b\ge1$, and \eqref{eq:pureproduct} gives $p^aq^b\mid M$. In the $p$ direction, successively refine the full intersections of $S$ with classes modulo $p^d$, stopping when an intersection lies in one class modulo $q$ or when $d=T_p-1$. As in \eqref{eq:qmass}, an intersection reached at modulus $p^d$ has cardinality $M/p^{|I_p(S)\cap[d]|}$. Each part contained in one $q$-residue class therefore has cardinality divisible by $M/p^a$.

A part reached at $d=T_p-1$ that contains points in two classes modulo $q$ lies in just one class modulo $p^{T_p}$, by \cref{thm:offaxis} in the $p$ direction. The cube rule for $\Phi_{p^{T_p}q}$, applied to its single occupied row, shows that this part contains $M/(qp^a)$ points in each class modulo $q$. Since $\Phi_q\mid m_S$, the initial set $S$ meets every class modulo $q$, so the construction does not stop before the first $p$-refinement. Thus all the resulting parts are contained in single classes modulo $p$. It follows that $M/(qp^a)$ divides $S_{pq}(u,v)$ for every $u,v$. The construction in the $q$ direction gives $M/(pq^b)\mid S_{pq}(u,v)$. These are integers because $p^aq^b\mid M$ and $a,b\ge1$, and their least common multiple is $M/(pq)$.

Fix $u\in\Z_p$. If every part contained in $S_{u\bmod p}$ were contained in a single class modulo $q$, then $M/p^a$ would also divide $S_{pq}(u,v)$ for every $v$. Together with divisibility by $M/(pq)$, this would make each positive count at least $M/p$. But every class modulo $q$ contains only $M/q<M/p$ points of $S$. Hence at least one part reached at $d=T_p-1$ within $S_{u\bmod p}$ meets more than one class modulo $q$. That part contributes a positive count for every $v$, so each $S_{pq}(u,v)$ is a positive multiple of $M/(pq)$. Since
\[
\sum_{v\in\Z_q}S_{pq}(u,v)=M/p,
\]
all these counts equal $M/(pq)$.
\end{proof}

\section{The first missing \texorpdfstring{$q$}{q}-divisor}\label{sec:missing}
In the proof of \cref{thm:main}, we choose a pd-tile that does not tile with the ambient order $p^Kq^H$ minimal. The reductions in \cref{sec:reduction} leave the case described below. The results of this section require only the displayed assumptions; minimality will be used in \cref{sec:mainproof} to obtain a contradiction after deleting a digit.

Let $p<q$ and let $S\subseteq G=\Z_{p^Kq^H}$ have a step-function pd-tiling complement $h$ such that
\begin{equation}\label{eq:assumptions}
\Phi_p\Phi_q\mid m_S,\qquad \supp h\not\subseteq U_p,\qquad \supp h\not\subseteq U_q.
\end{equation}
Write $M=|S|$, $I_p=I_p(S)$ and $I_q=I_q(S)$. By \cref{cor:escape}, $K,H\ge2$ and $I_q\ne[H]$.

\Needspace{9\baselineskip}
The \textbf{first missing pure $q$-divisor} means the first cyclotomic factor absent from the ordered list $\Phi_q,\Phi_{q^2},\ldots,\Phi_{q^H}$ of possible factors of $m_S$. Thus, for $t=\min([H]\setminus I_q)$, all factors $\Phi_q,\ldots,\Phi_{q^{t-1}}$ divide $m_S$, while $\Phi_{q^t}$ does not. By \cref{lem:pure}, the projection modulo $q^{t-1}$ is uniform. The next theorem shows that above each of these residues, all points occupy just one of the $q$ possible residues modulo $q^t$. In base-$q$ notation, the digit multiplying $q^{t-1}$ is therefore determined by the lower digits.
\begin{theorem}\label{thm:digit}
Assume \eqref{eq:assumptions} and let $t=\min([H]\setminus I_q)$. Then $t\ge2$. For every $r\in\Z_{q^{t-1}}$, there is exactly one $c\in\{0,\ldots,q-1\}$ such that
\[
S_{q^t}(r+cq^{t-1})>0.
\]
\end{theorem}

For example, if $q=3$, $\Phi_3\Phi_9\mid m_S$ and $\Phi_{27}\nmid m_S$, then $t=3$. For each $r\bmod9$, the possible residues modulo $27$ are $r$, $r+9$ and $r+18$. Under \eqref{eq:assumptions}, the theorem says that exactly one of these three classes meets $S$. This concentration follows from the pd-tiling restrictions, not from the missing factor alone. Deleting this determined digit by \cref{lem:delete} will produce a counterexample in a smaller group.

\Needspace{6\baselineskip}
To prove the theorem, we first show that whenever the initial factors $\Phi_q,\ldots,\Phi_{q^B}$ are present, every class modulo $q^k$, $k\le B$, contains a point in every class modulo $p$.
\begin{proposition}\label{prop:full}
Assume \eqref{eq:assumptions}. If $[B]\subseteq I_q$ with $B\ge1$, then
\[
S_{pq^k}(u,b)>0\qquad(1\le k\le B,\ u\in\Z_p,\ b\in\Z_{q^k}).
\]
\end{proposition}

For the proof, fix $B$ as in \cref{prop:full}. Let $\mu=v_q(M)$. By \eqref{eq:pureproduct}, $\mu\ge|I_q|\ge B$, and $B<T_q$ for the index $T_q$ of \cref{thm:offaxis}.

\subsection{Fourier coefficients for a fixed \texorpdfstring{$q$}{q}-valuation}
Define $f:\widehat G\to\mathbb R$ by $f(\chi)=M\widehat h(\chi)/|G|$, as in \cref{lem:dual}. For $0\le i\le K$ and $0\le j\le H$, let $f_{ij}=f(\chi)$ for a character $\chi$ of order $p^iq^j$. This is independent of the choice of $\chi$ because unit invariance of $h$ gives unit invariance of $\widehat h$ and $f$, and characters of the same order form one unit orbit. In particular $f_{00}=1$. If $f_{ij}>0$ and $(i,j)\ne(0,0)$, then \eqref{eq:forceddivisor} gives $\Phi_{p^iq^j}\mid m_S$.
Throughout, $h$ denotes the pd-tiling complement on $G$, whereas $f_{ij}$ denotes its normalized Fourier coefficient on the characters of order $p^iq^j$. The entries $n_{u,v}$ in \cref{lem:cuboid} are point counts of a projected multiset.

For $(\ell,L)=(p,K)$ or $(q,H)$, define
\[
c_{\ell^a}(z)=\sum_{\substack{\chi\in\widehat{\Z_{\ell^L}}\\\ord(\chi)=\ell^a}}\chi(z),\qquad
z\in\Z_{\ell^L},\quad0\le a\le L.
\]
Thus $c_{\ell^a}$ is a function on the corresponding prime-power group, and $c_1(z)=1$. For $a\ge1$ and $z\ne0$ it has the values
\[
c_{\ell^a}(z)=\begin{cases}
\varphi(\ell^a),&a\le v_\ell(z),\\
-\ell^{a-1},&a=v_\ell(z)+1,\\
0,&a>v_\ell(z)+1.
\end{cases}
\]
This follows by subtracting the character sums over orders dividing $\ell^a$ and $\ell^{a-1}$. At $z=0$, all the characters equal $1$, so $c_{\ell^a}(0)=\varphi(\ell^a)$. For $0\le j<B$, define the nonnegative function $F_j:\Z_{p^K}\to\mathbb R$ by $F_j(x)=Mh(x,q^j)$. Fourier inversion, with the first-coordinate characters grouped by their orders, gives
\begin{align}
F_j(x)&=Mh(x,q^j)=\sum_{i=0}^KC_{ij}c_{p^i}(x),\label{eq:slice}\\
C_{ij}&=\sum_{a=0}^j\varphi(q^a)f_{ia}-q^jf_{i,j+1}.\label{eq:C}
\end{align}

\Needspace{6\baselineskip}
Subgroup averages of $F_j$ identify the first level where it vanishes and force a positive mixed Fourier coefficient at that level.
\begin{lemma}\label{lem:cutoff}
Fix $0\le j<B$. For $0\le d\le K$, the average of $F_j$ on $p^d\Z_{p^K}$ is
\[
\Sigma_d^j=\frac1{p^{K-d}}\sum_{x\in p^d\Z_{p^K}}F_j(x)=\sum_{i=0}^d\varphi(p^i)C_{ij}.
\]
For $1\le i\le K$ and $v_p(x)=i-1$, we have
\begin{equation}\label{eq:shell}
F_j(x)=\Sigma_{i-1}^j-p^{i-1}C_{ij}.
\end{equation}
Let
\[
r_j=\min\{d\in\{0,\ldots,K\}:\Sigma_d^j=0\},
\]
with $r_j=\infty$ if this set is empty. If $r_j<\infty$, then $C_{ij}=0$ for $i>r_j$. If $r_j=0$, all $C_{ij}$ are zero. If $1\le r_j\le K$, then
\begin{equation}\label{eq:cutoff}
C_{r_j,j}<0,\qquad f_{r_j,j+1}>0,\qquad F_j(x)>0\quad\text{when }v_p(x)=r_j-1.
\end{equation}
When $r_j=\infty$, we have $F_j(0)>0$.
\end{lemma}
\begin{proof}
A character of order $p^i$ is trivial on $p^d\Z_{p^K}$ exactly when $i\le d$. This gives the average. The character sum formula gives \eqref{eq:shell}. Since $F_j\ge0$, a zero average forces vanishing on the entire subgroup and hence all later averages are zero. Their consecutive differences give the assertion about $C_{ij}$. At the first zero average $r_j\ge1$, we have
\[
\varphi(p^{r_j})C_{r_j,j}=-\Sigma_{r_j-1}^j<0.
\]
Equation \eqref{eq:C} then gives $f_{r_j,j+1}>0$, and \eqref{eq:shell} gives positivity at $v_p(x)=r_j-1$. The average at $d=K$ is $F_j(0)$.
\end{proof}

\subsection{The cube rule within a congruence class}
Write $S(P,\beta)$ for the points of $S$ with first coordinate in a class $P\bmod p^d$ and second coordinate $\beta\bmod q^j$, where $\beta\in\Z_{q^j}$. Thus $S(P,\beta)$ is an intersection of $S$ with a congruence class modulo $p^dq^j$. If $t\le j$, write $\beta_t$ for $\beta\bmod q^t$.

An arbitrary intersection $S(P,\beta)$ is not assumed to pd-tile. The arguments below use the global complement $h$, its Fourier identities, the cube rule, and the difference restriction \eqref{eq:differences}.

Fix a class $P$ modulo $p^{i-1}$ and two of its classes $P_u,P_{u'}$ modulo $p^i$. For a chain of residues $\beta_t$ put
\[
\Delta_t=|S(P_u,\beta_t)|-|S(P_{u'},\beta_t)|.
\]
If $f_{it}>0$ for $t\ge1$, then $\Phi_{p^iq^t}\mid m_S$. The cube rule gives the same difference for every class modulo $q^t$ inside $\beta_{t-1}$, so
\begin{equation}\label{eq:delta}
\Delta_t=\Delta_{t-1}/q.
\end{equation}

\Needspace{6\baselineskip}
The next lemma propagates equality of the $p$-refinement counts along a fixed chain of $q$-residues.
\begin{lemma}\label{lem:fixed}
Let $P$ be a class modulo $p^{i-1}$ and $\beta\in\Z_{q^j}$, where $j<B$. Suppose $C_{ij}>0$ and that for every $1\le t\le j$,
\begin{equation}\label{eq:fixed-condition}
S(P,\beta_{t-1})=S(P,\beta_t)\quad\text{or}\quad C_{i,t-1}=0.
\end{equation}
Then
\[
|S(P_u,\beta)|=|S(P_{u'},\beta)|
\]
for every two classes $P_u,P_{u'}$ modulo $p^i$ contained in $P$.
\end{lemma}
\begin{proof}
By \eqref{eq:C}, there is a least $m\le j$ with $f_{im}>0$. If $m=0$, then $\Phi_{p^i}\mid m_S$ and $\Delta_0=0$. If $m\ge1$, then $C_{i,m-1}=-q^{m-1}f_{im}<0$, so $S(P,\beta_{m-1})$ is contained in the single class $\beta_m$ modulo $q^m$. The cube rule for $\Phi_{p^iq^m}$ gives $\Delta_m=0$, since the other columns are empty.

For $m<t\le j$, if the first alternative in \eqref{eq:fixed-condition} holds, then $\Delta_t=\Delta_{t-1}$. In the other case, \eqref{eq:C} gives
\[
q^{t-1}f_{it}=\sum_{a=0}^{t-1}\varphi(q^a)f_{ia}>0,
\]
as the sum includes $f_{im}$. Use \eqref{eq:delta}. In either case $\Delta_{t-1}=0$ implies $\Delta_t=0$. This holds for every pair $P_u,P_{u'}$.
\end{proof}

\subsection{Successive refinements of the congruence classes}
We refine by multiplying the current modulus by $p$ or $q$.
This uses the cube rule on successive divisors, following the multiscale cuboid approach of \cite[Section 5]{KLMS} and \cite[Section 5.3]{LL}. Arithmetic divisibility obtained by comparing cuboid evaluations at successive scales also appears in \cite[Section 6.4]{LM}. Here the signs of the coefficients $C_{ij}$ additionally determine how the occupied congruence classes can split.
For each part we keep the chain of congruence classes that produced it, including the modulus at a step with only one occupied class.

\Needspace{9\baselineskip}
The next lemma records two facts about these partitions. An equal split divides a part size by $p$ or $q$, so after $k$ refinements in the $q$ coordinate every part size retains a factor $q^{\mu-k}$. In addition, an equal split in the $p$ coordinate records a positive coefficient $C_{ij}$. The proof uses this information again at later $q$-moduli to preserve equal counts inside finer $p$-classes. Both facts are needed for the divisibility argument in \cref{sec:missing-residue}.
\begin{lemma}\label{lem:tree}
There are partitions $\mathcal P_0,\ldots,\mathcal P_B$ of $S$ into nonempty sets $S(P,\beta)$, with $\mathcal P_0=\{S\}$ and $\beta\in\Z_{q^k}$ in $\mathcal P_k$. The passage from $\mathcal P_{k-1}$ to $\mathcal P_k$ uses successive refinements in the $p$ coordinate followed by one refinement modulo $q^k$. Each refinement intersects its current part with the residue classes for the next modulus. Either only one of these intersections is nonempty, or all of them are nonempty and have equal cardinalities. If a refinement from $p^{i-1}$ to $p^i$ at $q$-modulus $q^j$ has $p$ nonempty intersections of equal cardinality, then $C_{ij}>0$.

If $P$ is a class modulo $p^d$ in a part $S(P,\beta)$ of $\mathcal P_k$, then for every $1\le t\le k$,
\begin{equation}\label{eq:class-condition}
S(P,\beta_{t-1})=S(P,\beta_t)\quad\text{or}\quad r_{t-1}\le d.
\end{equation}
For $k\ge1$ we have $d\ge1$, and each part has size
\begin{equation}\label{eq:leafmass}
\frac{M}{p^aq^e}\qquad\text{for integers }a\ge0,\quad0\le e\le k.
\end{equation}
\end{lemma}
\begin{proof}
Start with $\mathcal P_0$. Condition \eqref{eq:class-condition} persists when $P$ is replaced by a finer class. At a step to $p^i$ with $i>d$, it implies \eqref{eq:fixed-condition}, since $i>r_{t-1}$ gives $C_{i,t-1}=0$ by \cref{lem:cutoff}.

Consider a part $S(P,\beta)$ of $\mathcal P_{k-1}$, with $P$ modulo $p^d$, and put $r=r_{k-1}$. If it is contained in one class modulo $q^k$, use that class. In this case the first alternative in \eqref{eq:class-condition} holds for $t=k$. Otherwise proceed as follows.

\smallskip\noindent\emph{Case 1. $d<r$.}
At a step from $p^{i-1}$ to $p^i$ with $i<r$, consider the value of $F_{k-1}$ at $v_p(x)=i-1$. If it is positive, then there is just one occupied class modulo $p^i$, since there are at least two classes modulo $q^k$ and \eqref{eq:differences} applies. If it is zero, \eqref{eq:shell} and $\Sigma_{i-1}^{k-1}>0$ give $C_{i,k-1}>0$. Now \cref{lem:fixed} gives $p$ classes of equal size. Continue in each nonempty class, finishing in the $q$ direction as soon as only one class modulo $q^k$ remains.

If $r<\infty$ and there is still more than one $q^k$ class at $p$-modulus $p^{r-1}$, \eqref{eq:cutoff} gives one occupied class modulo $p^r$ and $f_{rk}>0$. The cube rule for $\Phi_{p^rq^k}$, applied to the single occupied row, gives equal counts in all $q$ classes modulo $q^k$. We use these classes for the partition. Each has $d=r$, giving the second alternative in \eqref{eq:class-condition}. If $r=\infty$, then $F_{k-1}(0)>0$. Two points with the same first coordinate cannot have different $q^k$ residues inside $\beta$. Thus by the time we reach $p^K$, every part is contained in one class modulo $q^k$.

\smallskip\noindent\emph{Case 2. $d\ge r$.}
First suppose $r\ge1$ and let $P_0$ be the class modulo $p^{r-1}$ containing $P$. Consider the full intersection $S(P_0,\beta)$. It has at least two classes modulo $q^k$, since it contains $S(P,\beta)$. As in Case 1 at level $r$, it is contained in one class $P_r$ modulo $p^r$ and its $q^k$ counts are equal. The earlier chain of refinements leading to $P$ passed through $P_r$ in the $p$ coordinate. For $r=0$, take $P_r$ to be the whole first coordinate group. The counts of $S(P_r,\beta)$ modulo $q^k$ are then equal by $\Phi_{q^k}\mid m_S$.

We follow the earlier chain from $P_r$ to $P$, always counting within the fixed second-coordinate class $\beta\bmod q^{k-1}$. If an earlier node uses a first-coordinate class $Q$ and a second-coordinate residue $\gamma\bmod q^j$ on this chain, then $\gamma=\beta\bmod q^j$ and
\[
S(Q,\beta)=S(Q,\gamma)\cap\{(x,y):y\equiv\beta\pmod{q^{k-1}}\}.
\]
Thus an earlier $q$-refinement leaves this fixed intersection unchanged. At a $p$-refinement with one occupied class, the intersection is contained entirely in that same class. Consider an earlier equal $p$-refinement to $p^i$ with $i>r$. At that time the second-coordinate modulus was $q^j$ for some $j\le k-2$, and $C_{ij}>0$. Hence
\[
\sum_{a=0}^{k-1}\varphi(q^a)f_{ia}>0.
\]
Since $i>r$, we have $C_{i,k-1}=0$. Equation \eqref{eq:C} now gives $f_{ik}>0$. Apply the cube rule for $\Phi_{p^iq^k}$ in the current $p^{i-1}$ class and the fixed $q^{k-1}$ class $\beta$. The column sums agree by the equality of the $q^k$ counts up to this step. The cube rule makes the counts equal in each row, so the equality persists in each class modulo $p^i$. This proves equality of the $q^k$ counts in $S(P,\beta)$. Refining into these $q$ classes gives the second alternative of \eqref{eq:class-condition}.

At each step we keep all nonempty classes, so we obtain a partition and \eqref{eq:class-condition} holds for its parts. Only an equal refinement divides the size, by $p$ or $q$. There are at most $k$ refinements in the $q$ coordinate, proving \eqref{eq:leafmass}.

To see that the first step reaches $p$-modulus $p$, note that $F_0$ is nonzero by $\supp h\not\subseteq U_q$. Also $F_0$ vanishes on the units by \cref{thm:offaxis} and $\Phi_q\mid m_S$. Thus $C_{10}=\Sigma_0^0>0$ and $\Sigma_1^0=p\Sigma_0^0>0$. This gives $r_0>1$. Since $S$ meets every class modulo $q$, Case 1 starts with the equal refinement modulo $p$. All subsequent parts remain in a single class modulo $p$.
\end{proof}

\Needspace{12\baselineskip}
\subsection{Divisibility when a residue is missing}\label{sec:missing-residue}
\par\begingroup
Fix a class $u\bmod p$ and a residue $\beta\bmod q^{k-1}$. Refining the second coordinate from modulus $q^{k-1}$ to $q^k$ gives the $q$ counts
\[
n_j=S_{pq^k}(u,\beta+jq^{k-1}),\qquad 0\le j<q,
\]
where $\beta$ is represented in $\{0,\ldots,q^{k-1}-1\}$. Their sum is $S_{pq^{k-1}}(u,\beta)$. A \textbf{missing residue} here means $n_j=0$ for one $j$, although this sum is positive. We will show that this forces $q^{\mu-k+1}$ to divide \emph{all} the counts $n_j$. This is one extra factor of $q$ compared with the part sizes of $\mathcal P_k$ in \cref{lem:tree}. Combined with a second divisibility estimate from the $q$-direction partition, it gives a common divisor $M/(pq^{k-1})$. Since each count is at most $M/q^k$ and $p<q$, every count would have to vanish. This contradicts the positive sum and proves \cref{prop:full}.
\par\endgroup
\begin{lemma}\label{lem:sibling}
Let $2\le k\le B$. Suppose $S_{pq^{k-1}}(u,\beta)>0$ and $S_{pq^k}(u,b_0)=0$, where $\beta=b_0\bmod q^{k-1}$. Then
\begin{equation}\label{eq:gain}
q^{\mu-k+1}\mid S_{pq^k}(u,b)\qquad\text{for every }b\equiv\beta\pmod{q^{k-1}}.
\end{equation}
\end{lemma}
\begin{proof}
If $\Phi_{pq^k}\mid m_S$, the cube rule in the class $\beta$ makes the row for $u$ constant, since the column sums are $M/q^k$ by \cref{lem:pure}. This is impossible because the row has a zero entry and positive sum. Thus $f_{1k}=0$.

We first show $r_{k-1}\ge2$. If $F_{k-1}\equiv0$, then \eqref{eq:C} gives
\[
0=C_{1,k-1}=\sum_{a=0}^{k-1}\varphi(q^a)f_{1a}.
\]
Thus $f_{10}=f_{11}=0$. Evaluating $Mh(x,y)$ when both coordinates are units gives $1-f_{10}-f_{01}+f_{11}=0$, because $h$ vanishes there by \cref{thm:offaxis}. This would give $f_{01}=1$. Then $F_0$ has mean $C_{00}=1-f_{01}=0$ and vanishes everywhere, contrary to $\supp h\not\subseteq U_q$. Hence $\Sigma_0^{k-1}>0$. Since $f_{1k}=0$, we have $C_{1,k-1}\ge0$ and therefore $\Sigma_1^{k-1}>0$.

Take the parts of $\mathcal P_{k-1}$ in the classes $u\bmod p$ and $\beta\bmod q^{k-1}$. They partition that intersection and each has size divisible by $q^{\mu-k+1}$ by \eqref{eq:leafmass}. We further refine in the $p$ direction until each part lies in one class modulo $q^k$. At a step to $p^i$ before $r_{k-1}$, the same argument as in Case 1 of \cref{lem:tree} gives either one occupied class or $p$ classes of equal size. Condition \eqref{eq:class-condition} continues to apply. Either operation preserves divisibility of the size by $q^{\mu-k+1}$.

If $r=r_{k-1}<\infty$, consider a class $Q$ modulo $p^{r-1}$ contained in the fixed class $u\bmod p$. This containment is possible because $r\ge2$, as proved above. We claim that the points of $S(Q,\beta)$ lie in one class modulo $q^k$. Otherwise \eqref{eq:cutoff} and \eqref{eq:differences} would place them in just one class modulo $p^r$. But $f_{rk}>0$ gives the cube rule for $\Phi_{p^rq^k}$. Its column corresponding to $b_0$ is empty, since $Q$ is contained in $u\bmod p$ and $S_{pq^k}(u,b_0)=0$. The cube rule then makes all $p^r$-rows equal in every column, contradicting a nonempty array with only one occupied row. Any part that starts at a finer $p$-modulus is contained in one such $Q$ and can stop immediately. If $r_{k-1}=\infty$, the refinement terminates by $p^K$ because $F_{k-1}(0)>0$. Summing the resulting cardinalities in each class modulo $q^k$ proves \eqref{eq:gain}.
\end{proof}

\begin{proof}[Proof of \cref{prop:full}]
For $k=1$ use \cref{lem:joint}. Suppose the assertion holds at $k-1$ and $2\le k\le B$. Put $b_*=|I_q\cap[T_q-1]|$. Use the $q$-direction partition from the proof of \cref{lem:joint}, retaining the standing assumption $p<q$. Refine each intersection of $S$ with a $q$-residue class until it lies in one class modulo $p$, or until the $q$-modulus is $q^{T_q-1}$. By the induction hypothesis, for every $d\le k-1$, each class modulo $q^d$ contains points of $S$ in every class modulo $p$. Hence no branch stops in a single $p$-class before reaching modulus $q^k$. Each part contained in one $p$-class has cardinality divisible by $M/q^{b_*}$. Each part that still meets two $p$-classes at the last level contributes $M/(pq^{b_*})$ points to every class modulo $p$, by the cube rule for $\Phi_{pq^{T_q}}$. Consequently
\[
\frac{M}{pq^{b_*}}\mid S_{pq^k}(u,b)\qquad(u\in\Z_p,\ b\in\Z_{q^k}).
\]
Suppose $S_{pq^k}(u,b_0)=0$. For $\beta=b_0\bmod q^{k-1}$, \cref{lem:sibling} applies by the induction hypothesis. Here $b_*\ge k$, $\mu=v_q(M)\ge b_*$, and $p\mid M$, by \eqref{eq:pureproduct}. To check the following least common multiple, write $M=q^\mu m_0$ with $q\nmid m_0$. Then $p\mid m_0$, and the two arguments of the least common multiple are $(m_0/p)q^{\mu-b_*}$ and $q^{\mu-k+1}$. Combining the two divisibility statements gives
\[
\lcm\!\left(\frac{M}{pq^{b_*}},q^{\mu-k+1}\right)
=\frac{M}{pq^{k-1}}\ \mid\ S_{pq^k}(u,b)
\qquad(b\equiv\beta\pmod{q^{k-1}}).
\]
But every such count is at most $M/q^k$ by \cref{lem:pure}, and $M/q^k<M/(pq^{k-1})$. All these counts are zero, contradicting $S_{pq^{k-1}}(u,\beta)>0$. The induction is complete.
\end{proof}

\begin{proof}[Proof of \cref{thm:digit}]
Let $t$ be the first index with $\Phi_{q^t}\nmid m_S$. Then $2\le t\le T_q$, so $b_{t-1}>0$ by \cref{thm:offaxis}. By \cref{prop:full} with $B=t-1$, each intersection $S_{r\bmod q^{t-1}}$ contains points in every class modulo $p$. Fix $r$, and choose two such points with distinct first-coordinate residues modulo $p$. Write these points as $(x,y)$ and $(x',y')$, with
\[
y=r+cq^{t-1}+q^tz,\qquad y'=r+c'q^{t-1}+q^tz',\qquad0\le c,c'<q.
\]
If $c\ne c'$, then
\[
y-y'=q^{t-1}\bigl(c-c'+q(z-z')\bigr),\qquad v_q(y-y')=t-1.
\]
Since $p\nmid x-x'$ and $b_{t-1}>0$, this would give $h(x-x',y-y')>0$, contradicting \eqref{eq:differences}. Thus the two chosen points have the same second-coordinate residue modulo $q^t$. If another point of $S_{r\bmod q^{t-1}}$ had a different residue modulo $q^t$, applying the same restriction to its difference with each of the two chosen points would force its first coordinate to have both of their distinct residues modulo $p$, which is impossible. Thus all points of $S_{r\bmod q^{t-1}}$ have the same residue modulo $q^t$. This residue is unique and exists for every $r$, giving the assertion. The next $q$-digit therefore depends only on the lower $q$-digits, as required in \cref{lem:delete}.
\end{proof}

\section{Proof of the main theorem}\label{sec:mainproof}
\begin{proof}[Proof of \cref{thm:main}]
Fix $p<q$. If a pd-tile that does not tile exists, choose such a set $S\subseteq\Z_N$ with $N=p^Kq^H$ minimal. By \cref{lem:primepower}, $K,H\ge1$. By \cref{lem:descent}, $S$ is primitive and $\Phi_p\Phi_q\mid m_S$. Choose a step-function pd-tiling complement $h$ by \cref{lem:average}.

If $\supp h\subseteq U_p$ or $\supp h\subseteq U_q$, write $U$ for that subgroup. By \cref{lem:fibers}, the translated intersections $F_c=(S\cap(c+U))-c$ pd-tile $U$ with the common complement $h|_U$. By minimality of $N$, all these sets tile $U$. \Cref{thm:common} supplies a common tiling complement, and \cref{lem:fibers} then gives a tiling of $\Z_N$ by $S$, a contradiction. Thus \eqref{eq:assumptions} holds, and $K,H\ge2$ by \cref{cor:escape}. Apply \cref{thm:digit} and delete the determined digit by \cref{lem:delete}. The resulting set pd-tiles $\Z_{N/q}$ and does not tile it, contradicting minimality of $N$.
\end{proof}

\Needspace{6\baselineskip}
Every two-prime pd-tile consequently satisfies the Coven--Meyerowitz conditions and has the explicit digit complement.
\begin{corollary}\label{cor:original}
If $S$ pd-tiles $\Z_{p^Kq^H}$, then $S$ satisfies (T1) and (T2), and \eqref{eq:digits} gives a tiling complement in $\Z_{p^Kq^H}$. In particular $|S|\mid p^Kq^H$.
\end{corollary}
\begin{proof}
Apply \cref{thm:main,lem:CM}.
\end{proof}

\begin{proof}[Proof of \cref{cor:fuglede}]
Spectral sets and tiles pd-tile by \cite[Lemmas 1.2 and 1.3]{KMMS}. For the remaining implication, a pd-tile satisfies (T1) and (T2) by \cref{cor:original}. In the dual CRT coordinates set
\[
\Lambda_p=\left\{\sum_{i\in I_p(S)}e_ip^{K-i}:0\le e_i<p\right\},\qquad
\Lambda_q=\left\{\sum_{j\in I_q(S)}d_jq^{H-j}:0\le d_j<q\right\}.
\]
Put $\Lambda=\Lambda_p\times\Lambda_q$. By (T1), $|\Lambda|=|S|$. For two distinct elements of $\Lambda_p$, let $i$ be the largest index at which their digits differ. Their difference is divisible by $p^{K-i}$ but not by $p^{K-i+1}$, so it represents a character of order $p^i$, with $i\in I_p(S)$. The same argument applies to $\Lambda_q$. Consequently, for distinct $\lambda,\lambda'\in\Lambda$, the character $\lambda-\lambda'$ has order $p^iq^j$, where every positive index belongs to the corresponding set $I_p(S)$ or $I_q(S)$. The definitions and (T2) give
\[
\Phi_{\ord(\lambda-\lambda')}\mid m_S,\qquad\widehat{\one_S}(\lambda-\lambda')=0.
\]
Thus the characters in $\Lambda$ are pairwise orthogonal on $S$. Their number is $|S|$, so they form an orthogonal basis of $\ell^2(S)$, proving that $\Lambda$ is a spectrum. This is the spectrum associated with the Coven--Meyerowitz conditions in \cite{Laba}.
\end{proof}

\section{Construction of a three-prime pd-tile}\label{sec:construction}
We construct the set in \cref{thm:counterexample}.

\subsection{The set and its complement}
Put
\begin{equation}\label{eq:example-period}
n_0=162000=2^4\cdot3^4\cdot5^3=16\cdot81\cdot125,\qquad N=2n_0=324000.
\end{equation}
Use the standard Chinese remainder isomorphism
\[
\Z_{n_0}\longrightarrow\Z_{16}\times\Z_{81}\times\Z_{125},\qquad
x\longmapsto(x\bmod16,x\bmod81,x\bmod125).
\]
In these coordinates, define the following subsets of $\Z_{n_0}$,
\begin{align}
F_0&=\{0,\ldots,7\}\times\{0,\ldots,26\}\times\{5j:0\le j<25\},\label{eq:F0}\\
F_1&=\{2j:0\le j<8\}\times\{u+9v:0\le u<3,\ 0\le v<9\}\times\{0,\ldots,24\}.\label{eq:F1}
\end{align}
The three coordinates are taken in $\Z_{16}$, $\Z_{81}$, $\Z_{125}$, respectively. Now define
\begin{equation}\label{eq:example-A}
A=\{2x\bmod N:x\in F_0\}\cup\{2x+1\bmod N:x\in F_1\}\subset\Z_N.
\end{equation}
The map $x\mapsto2x$ is an isomorphism from $\Z_{n_0}$ onto the even subgroup of $\Z_N$, and the second map is its translate by $1$. Both maps are injective, and their images lie in disjoint cosets. Thus
\begin{equation}\label{eq:example-size}
|F_0|=|F_1|=8\cdot27\cdot25=5400=\frac{n_0}{30},\qquad |A|=10800=\frac{N}{30}.
\end{equation}
The ambient group here is the cyclic group $\Z_N$; the construction uses its even subgroup, rather than a direct-product identification with $\Z_2\times\Z_{n_0}$.

For $d\mid n_0$ with $d>1$, let $\mu_d$ be the \textbf{uniform probability} on the elements of $\Z_{n_0}$ of additive order exactly $d$,
\begin{equation}\label{eq:order-probability}
\mu_d(x)=\begin{cases}
1/\varphi(d),&\ord(x)=d,\\
0,&\text{otherwise}.
\end{cases}
\end{equation}
Here $\varphi$ is Euler's totient function, and $\delta_0$ denotes the unit mass at the origin. Define
\begin{equation}\label{eq:example-g}
g=\delta_0+15\mu_{162000}+5\mu_{27000}+4\mu_{13500}+\mu_{1350}+2\mu_{90}+2\mu_{15}.
\end{equation}
For each supported order class, write $c_j$ for the common value of $\gcd(x,n_0)$, put $d_j=n_0/c_j$, and let $m_j$ be the total mass assigned to that class. The complete data are
\[
\begin{array}{c|r|r|r|r|c}
j&c_j&d_j&m_j&\varphi(d_j)&m_j/\varphi(d_j)\\\hline
0&1&162000&15&43200&1/2880\\
1&6&27000&5&7200&1/1440\\
2&12&13500&4&3600&1/900\\
3&120&1350&1&360&1/360\\
4&1800&90&2&24&1/12\\
5&10800&15&2&8&1/4
\end{array}
\]
In particular, $g(0)=1$; if $x\ne0$ and $\gcd(x,n_0)=c_j$, then $g(x)=m_j/\varphi(d_j)$. It is zero on every other nonzero class. Let its support away from the origin be
\begin{equation}\label{eq:example-E}
E=\{x\in\Z_{n_0}:\gcd(x,n_0)\in\{1,6,12,120,1800,10800\}\}.
\end{equation}
Then $\supp g=\{0\}\cup E$, and
\begin{equation}\label{eq:example-gmass}
g\ge0,\qquad g(0)=1,\qquad\sum_{x\in\Z_{n_0}}g(x)=30.
\end{equation}
Finally, define the rational function $h$ on all of $\Z_N$ by
\begin{equation}\label{eq:example-h}
h(2x)=g(x)\quad(x\in\Z_{n_0}),\qquad h(y)=0\quad(y\text{ odd}).
\end{equation}
We prove each assertion of \cref{thm:counterexample} below.

\subsection{Fourier nonnegativity at every character}
\subsubsection{Character averages on primary order classes}
First consider the elements of $\Z_{p^L}$ of order exactly $p^b$, where $b\ge1$. They have the form $p^{L-b}u$, where $u$ ranges over the units modulo $p^b$. For the character with parameter $k$, the average is
\begin{equation}\label{eq:primary-average}
\begin{aligned}
\frac1{\varphi(p^b)}\sum_{\substack{u\bmod p^b\\p\nmid u}}e^{-2\pi iku/p^b}
&=\frac{\displaystyle\sum_{u\bmod p^b}e^{-2\pi iku/p^b}-\displaystyle\sum_{v\bmod p^{b-1}}e^{-2\pi ikv/p^{b-1}}}{p^{b-1}(p-1)}\\
&=\frac{p^b\one_{\{p^b\mid k\}}-p^{b-1}\one_{\{p^{b-1}\mid k\}}}{p^{b-1}(p-1)}.
\end{aligned}
\end{equation}
Thus the average is $1$ if $p^b\mid k$, is $-1/(p-1)$ if $p^{b-1}\mid k$ but $p^b\nmid k$, and is $0$ otherwise. For $b=0$, the class consists only of the origin and the average is $1$.

In the remainder of this subsection, $p\in\{2,3,5\}$ and $L=v_p(n_0)$. Fix a nontrivial $p$-primary character of order exactly $p^s$, with $1\le s\le L$. Its parameter satisfies $v_p(k)=L-s$. The $p$-primary coordinate of the $j$th order class has order $p^{L-v_p(c_j)}$. By \eqref{eq:primary-average}, its average $r_{p,j}$ is
\begin{equation}\label{eq:primary-r}
r_{p,j}=\begin{cases}
0,&v_p(c_j)<s-1,\\
-1/(p-1),&v_p(c_j)=s-1,\\
1,&v_p(c_j)>s-1.
\end{cases}
\end{equation}
For a trivial primary character, $r_{p,j}=1$ for every $j$.

\subsubsection{The exact coefficients at pure characters}
Call a character \textbf{pure} if exactly one of its primary components is nontrivial. Define the tail masses, including the mass at the origin, by
\begin{equation}\label{eq:tail-masses}
T_j=1+\sum_{\ell=j}^5m_\ell\quad(0\le j\le5),\qquad T_6=1.
\end{equation}
Their values are
\begin{equation}\label{eq:tail-values}
(T_0,T_1,T_2,T_3,T_4,T_5,T_6)=(30,15,10,6,5,3,1).
\end{equation}
The valuation sequences of the order-class chain are
\[
\begin{aligned}
(v_2(c_j))_{j=0}^5&=(0,1,2,3,3,4),\\
(v_3(c_j))_{j=0}^5&=(0,1,1,1,2,3),\\
(v_5(c_j))_{j=0}^5&=(0,0,0,1,2,2).
\end{aligned}
\]
Each sequence is nondecreasing. For every nontrivial primary character in this example, the set $\{j:v_p(c_j)=s-1\}$ is a nonempty interval $[\alpha,\beta]$. Formula \eqref{eq:primary-r} therefore gives the coefficient at the corresponding pure character $\chi_p$ as
\begin{equation}\label{eq:pure-gcoeff}
\widehat g(\chi_p)=1+\sum_{j>\beta}m_j-\frac1{p-1}\sum_{j=\alpha}^\beta m_j
=\frac{pT_{\beta+1}-T_\alpha}{p-1}.
\end{equation}
Substituting \eqref{eq:tail-values} gives the full table,
\[
\begin{array}{c|c|c|c}
\text{Prime }p&\text{Character order }p^s&\text{Negative interval }[\alpha,\beta]&\widehat g(\chi_p)\\\hline
2&2&[0,0]&0\\
2&4&[1,1]&5\\
2&8&[2,2]&2\\
2&16&[3,4]&0\\\hline
3&3&[0,0]&15/2\\
3&9&[1,3]&0\\
3&27&[4,4]&2\\
3&81&[5,5]&0\\\hline
5&5&[0,2]&0\\
5&25&[3,3]&19/4\\
5&125&[4,5]&0
\end{array}
\]
Here the negative interval is the block of indices on which $r_{p,j}<0$. In particular, every pure-character coefficient is nonnegative. For example, the coefficients at orders $4$ and $25$ are $2T_2-T_1=5$ and $(5T_4-T_3)/4=19/4$, respectively.

\subsubsection{Choosing the largest right endpoint}
It remains to treat characters with more than one nontrivial primary component. Under the Chinese remainder isomorphism, each exact-order class is a Cartesian product of primary order classes. Hence, for an arbitrary character $\chi$, the average on the $j$th class is
\[
R_j=\prod_{p\in\{2,3,5\}}r_{p,j},\qquad
\widehat g(\chi)=1+\sum_{j=0}^5m_jR_j.
\]
At the trivial character this coefficient is $30$. Suppose now that $\chi$ is nontrivial.

For each nontrivial primary component, let $[\alpha_p,\beta_p]$ be its negative interval. Set
\[
a=\max_p\alpha_p,\qquad b=\max_p\beta_p,
\]
and choose a component $p_*$ with $\beta_{p_*}=b$. Since $\alpha_p\le\beta_p\le b$ for every component, we have $a\le b$. For $j<a$, a component whose left endpoint is $a$ still has value zero, so $R_j=0$. For $j>b$, every component has value $1$, so $R_j=1$. If $a\le j\le b$, then
\[
\alpha_{p_*}\le a\le j\le b=\beta_{p_*},
\]
so the $p_*$ component has value $-1/(p_*-1)$ throughout this interval. Every other factor is real and has absolute value at most $1$. Consequently $R_j\ge-1/(p_*-1)$. Since $m_j\ge0$,
\begin{equation}\label{eq:mixed-gcoeff}
\begin{aligned}
\widehat g(\chi)&\ge T_{b+1}-\frac{T_a-T_{b+1}}{p_*-1}
=\frac{p_*T_{b+1}-T_a}{p_*-1}\\
&\ge\frac{p_*T_{\beta_{p_*}+1}-T_{\alpha_{p_*}}}{p_*-1}
=\widehat g(\chi_{p_*})\ge0.
\end{aligned}
\end{equation}
The second inequality uses the monotonicity of the tail masses and $\alpha_{p_*}\le a$. The last expression is the coefficient of the corresponding pure character in the table above. Thus
\begin{equation}\label{eq:gpd}
\widehat g\ge0\quad\text{on }\widehat{\Z_{n_0}}.
\end{equation}

\subsection{A common pd-tiling complement for the two base sets}
\subsubsection{Difference avoidance}
We first prove
\begin{equation}\label{eq:example-avoidance}
(F_0-F_0)\cap E=(F_1-F_1)\cap E=\varnothing.
\end{equation}
Divisibility by a power of $p$ can be read in the $p$-primary coordinate. For a zero coordinate in $\Z_{p^L}$, the truncated valuation is $L$. The valuations of the six classes $c_j$ were listed above.

For $F_0$, exclude the classes as follows.
\begin{enumerate}
\item Every $5$-primary coordinate is divisible by $5$, and so is every difference. This excludes $c_0,c_1,c_2$, whose $5$-adic valuations are zero.
\item An integer difference of $2$-primary coordinates belongs to $[-7,7]$. If divisible by $8$, it must be zero, hence zero in $\Z_{16}$. It cannot have $2$-adic valuation exactly $3$. This excludes $c_3,c_4$.
\item An integer difference of $3$-primary coordinates belongs to $[-26,26]$. If divisible by $27$, it must be zero, hence zero in $\Z_{81}$. It cannot have $3$-adic valuation exactly $3$. This excludes $c_5$.
\end{enumerate}
For $F_1$, the exclusions are as follows.
\begin{enumerate}
\item Every $2$-primary coordinate is even, so no difference lies in $c_0$.
\item A difference of $3$-primary coordinates is $(u-u')+9(v-v')$, with $-2\le u-u'\le2$. If divisible by $3$, it has $u=u'$ and is therefore divisible by $9$. Its $3$-adic valuation cannot be exactly $1$. This excludes $c_1,c_2,c_3$.
\item An integer difference of $5$-primary coordinates belongs to $[-24,24]$. If divisible by $25$, it must be zero, hence zero in $\Z_{125}$. It cannot have $5$-adic valuation exactly $2$. This excludes $c_4,c_5$.
\end{enumerate}
All six classes have been excluded in both cases, proving \eqref{eq:example-avoidance}.

\subsubsection{Equality forces the weak tiling identities}
Fix $i\in\{0,1\}$. Since $\supp g=\{0\}\cup E$, $g(0)=1$, and \eqref{eq:example-avoidance} holds, we have
\begin{equation}\label{eq:energy-space}
\sum_{x,y\in F_i}g(x-y)=|F_i|.
\end{equation}
Applying Fourier inversion to the left-hand side gives
\begin{equation}\label{eq:energy-fourier}
|F_i|=\frac1{n_0}\sum_{k\in\Z_{n_0}}\widehat g(k)|\widehat{\one_{F_i}}(k)|^2.
\end{equation}
Every term is nonnegative. Since $\widehat g(0)=30$ and $|F_i|=n_0/30$, the trivial-character term already equals
\[
\frac{30}{n_0}|F_i|^2=|F_i|.
\]
Every nontrivial-character term must therefore vanish,
\[
\widehat g(k)|\widehat{\one_{F_i}}(k)|^2=0\qquad(k\ne0).
\]
Where $\widehat g(k)>0$, this forces $\widehat{\one_{F_i}}(k)=0$; where $\widehat g(k)=0$, their product is already zero. Hence
\[
\widehat{\one_{F_i}}(k)\widehat g(k)=0\quad(k\ne0),\qquad
\widehat{\one_{F_i}}(0)\widehat g(0)=n_0.
\]
The convolution theorem and Fourier inversion now yield
\begin{equation}\label{eq:base-pd}
\one_{F_0}*g=\one_{F_1}*g=\one_{\Z_{n_0}}.
\end{equation}
Thus $g$ is a common pd-tiling complement for the two subsets.

\subsection{Lifting the complement to the cyclic group}
By \eqref{eq:example-h}, we have $h\ge0$ and $h(0)=g(0)=1$. For every $k\in\Z_N$,
\begin{equation}\label{eq:lifted-fourier}
\widehat h(k)=\sum_{x\in\Z_{n_0}}g(x)e^{-2\pi ik(2x)/(2n_0)}
=\widehat g(k\bmod n_0)\ge0.
\end{equation}
At an even point $2y$, only the even part of $A$ contributes to the convolution, because $h$ vanishes on odd elements. Likewise, at an odd point $2y+1$, only the odd part contributes. By \eqref{eq:base-pd},
\begin{align}
(\one_A*h)(2y)&=\sum_{x\in F_0}g(y-x)=1,\label{eq:lifted-even}\\
(\one_A*h)(2y+1)&=\sum_{x\in F_1}g(y-x)=1.\label{eq:lifted-odd}
\end{align}
This verifies all four conditions in \eqref{eq:pd}.

\section{Failure of tiling and spectrality}\label{sec:failure}
\subsection{Failure of translational tiling}\label{sec:nontiling}
With the standard integer representatives, both $2x$ and $2x+1$ lie between $0$ and $N-1$, and the two parts have different parities. Consequently the following is an identity of ordinary integer polynomials,
\begin{equation}\label{eq:mask-A}
m_A(X)=m_{F_0}(X^2)+Xm_{F_1}(X^2).
\end{equation}
First evaluate at the primitive fourth root $i$. The $2$-primary coordinates of $F_0$ are $0,\ldots,7$, equally split between the two parities. Those of $F_1$ are all even. Therefore
\[
m_{F_0}(-1)=0,\qquad m_{F_1}(-1)=5400,
\]
and
\begin{equation}\label{eq:fourth-root}
m_A(i)=5400i\ne0.
\end{equation}
Next let $\zeta$ be a primitive $32$nd root of unity and put $\eta=\zeta^2$, a primitive $16$th root. Since $16\mid n_0$, evaluation of a base mask at $\eta$ depends only on the coordinate modulo $16$. Each fixed $2$-primary coordinate occurs with $27\cdot25=675$ choices in the other two coordinates. Hence
\begin{align}
m_{F_0}(\eta)&=675\sum_{a=0}^7\eta^a=675\frac{1-\eta^8}{1-\eta}=\frac{1350}{1-\eta}\ne0,\label{eq:F0-eta}\\
m_{F_1}(\eta)&=675\sum_{j=0}^7\eta^{2j}=0.\label{eq:F1-eta}
\end{align}
Here $\eta^8=-1$, whereas $\eta^2$ is a primitive eighth root. Substituting into \eqref{eq:mask-A} gives
\begin{equation}\label{eq:thirtysecond-root}
m_A(\zeta)=\frac{1350}{1-\eta}\ne0.
\end{equation}
Suppose that $B\subset\Z_N$ satisfies $\one_A*\one_B=\one_{\Z_N}$. Summing both sides and using \eqref{eq:example-size} gives
\begin{equation}\label{eq:complement-size}
|B|=\frac{N}{|A|}=30.
\end{equation}
At any nontrivial $N$th root of unity $\theta$, the Fourier transform of the tiling identity gives
\[
m_A(\theta)m_B(\theta)=0.
\]
Since $4,32\mid N$, equations \eqref{eq:fourth-root} and \eqref{eq:thirtysecond-root} force $m_B(i)=m_B(\zeta)=0$. Cyclotomic irreducibility gives $\Phi_4\Phi_{32}\mid m_B$ in $\Z[X]$. Indeed, these two monic factors are distinct and coprime over $\Q$, and division by their product has integer quotient and remainder. Thus there is a polynomial $Q\in\Z[X]$ with
\[
m_B(X)=\Phi_4(X)\Phi_{32}(X)Q(X)=(X^2+1)(X^{16}+1)Q(X).
\]
Evaluation at $X=1$ yields
\[
30=m_B(1)=4Q(1),
\]
contradicting $4\nmid30$. Thus $A$ does not tile $\Z_N$ by translations.

\subsection{Failure of spectrality}
We prove nonspectrality directly. Write the ambient group in standard Chinese remainder coordinates as
\[
\Z_N\cong\Z_{32}\times\Z_{81}\times\Z_{125}.
\]
In $F_0$, fix the last two coordinates to be $(5,65)$. Since $65=5\cdot13$, these coordinates satisfy \eqref{eq:F0}. Their even lifts give
\begin{equation}\label{eq:even-fiber}
(2b,10,5)\in A\qquad(0\le b<8).
\end{equation}
In $F_1$, fix the last two coordinates to be $(45,2)$. Since $45=0+9\cdot5$, these satisfy \eqref{eq:F1}. Their odd lifts give
\begin{equation}\label{eq:odd-fiber}
(4j+1,10,5)\in A\qquad(0\le j<8).
\end{equation}
The last two coordinates are reduced modulo $81$ and $125$, respectively. Thus the fiber with last two coordinates $(10,5)$ contains the following set of $2$-primary coordinates,
\[
V=\{0,2,\ldots,14\}\cup\{1,5,\ldots,29\}\subset\Z_{32}.
\]
The differences
\[
1=1-0,\quad2=2-0,\quad4=4-0,\quad8=8-0,\quad16=17-1
\]
show that $A-A$ contains
\begin{equation}\label{eq:pure-differences}
(1,0,0),\ (2,0,0),\ (4,0,0),\ (8,0,0),\ (16,0,0),
\end{equation}
whose additive orders are $32,16,8,4,2$, respectively.

Suppose that $\Lambda$ is a spectrum of $A$. Then $|\Lambda|=|A|=10800$. The normalized character matrix
\[
U_{a,\lambda}=|A|^{-1/2}e^{2\pi ia\lambda/N}\qquad(a\in A,\ \lambda\in\Lambda)
\]
is square and has orthonormal columns, so its rows are orthonormal. Consequently, for every nonzero $d\in A-A$,
\begin{equation}\label{eq:spectrum-zeros}
\sum_{\lambda\in\Lambda}e^{2\pi i\lambda d/N}=0.
\end{equation}
The additive order of $d\in\Z_N$ equals the order of the root of unity $e^{2\pi id/N}$. Thus \eqref{eq:pure-differences} and \eqref{eq:spectrum-zeros} imply that the integer polynomial $m_\Lambda$ vanishes at a primitive root of each of the orders $2,4,8,16,32$. Only the orders of the differences are used here; the CRT element $(1,0,0)$ is not the element with integer representative $1$ in $\Z_N$.

By cyclotomic irreducibility, all five distinct monic factors divide $m_\Lambda$ in $\Z[X]$. Their product therefore divides it as well, so there is an $R\in\Z[X]$ such that
\[
m_\Lambda(X)=\Phi_2(X)\Phi_4(X)\Phi_8(X)\Phi_{16}(X)\Phi_{32}(X)R(X).
\]
Every displayed cyclotomic factor has value $2$ at $X=1$, so
\[
10800=|\Lambda|=m_\Lambda(1)=32R(1).
\]
This is impossible because $10800=16\cdot675$ and $675$ is odd. Hence $A$ is not spectral. Together with the preceding arguments, this completes the proof of \cref{thm:counterexample}.

\subsection{The construction and its scope}\label{sec:scope}
Each of the two base sets does tile $\Z_{n_0}$. Explicit complements are
\[
\begin{aligned}
D_0&=\{0,8\}\times\{0,27,54\}\times\{0,1,2,3,4\},\\
D_1&=\{0,1\}\times\{0,3,6\}\times\{0,25,50,75,100\}.
\end{aligned}
\]
In each coordinate, the omitted digits give a unique decomposition. Thus $F_0\oplus D_0=F_1\oplus D_1=\Z_{n_0}$, with $|D_0|=|D_1|=30$. They have no common tiling complement. If $D$ complemented both sets, the nonzero values $m_{F_1}(-1)$ and $m_{F_0}(\eta)$ established above would force $\Phi_2\Phi_{16}\mid m_D$, and hence $4\mid|D|=30$, a contradiction.

This gives a three-prime failure of the common-complement conclusion in \cref{thm:common}.
The construction uses two subsets that share a pd-tiling complement but have no common tiling complement. This observation alone does not prove that an arbitrary even--odd union fails to tile. The fourth- and thirty-second-order Fourier obstructions in the ambient group, established in \cref{sec:nontiling}, rule out every possible tiling complement of this particular set $A$.

The ambient order $2^5\cdot3^4\cdot5^3$ has three distinct prime divisors and is not square-free. The example is therefore outside both the two-prime cyclic groups $\Z_{p^Kq^H}$ and the square-free groups $\Z_{pqr}$.

For cyclotomic orders dividing the ambient order $N$, the example fails (T1), but satisfies (T2). To make these assertions precise, put $e_2=5$, $e_3=4$, $e_5=3$, and define
\[
I_\ell(A)=\{j\in\{1,\ldots,e_\ell\}:\Phi_{\ell^j}\mid m_A\}\qquad(\ell\in\{2,3,5\}).
\]
The pure cyclotomic factors of $m_A$ at orders dividing $N$ are described by
\begin{equation}\label{eq:example-pure-divisors}
I_2(A)=\{1,3,4\},\qquad I_3(A)=\{1,3\},\qquad I_5(A)=\{2\}.
\end{equation}
Here is a direct verification. The two parts of $A$ have equal size, so $m_A(-1)=0$. At primitive roots of orders $8$ and $16$, the two base masks evaluated at the square of the root both vanish; their $2$-primary factors are, respectively, $\sum_{a=0}^7X^a$ and $\sum_{j=0}^7X^{2j}$. The nonzero values at orders $4$ and $32$ were computed in \eqref{eq:fourth-root} and \eqref{eq:thirtysecond-root}.

For the $3$-primary coordinate, both base masks vanish at characters of orders $3$ and $27$. At order $9$, only the $F_0$ factor vanishes; at order $81$, only the $F_1$ factor vanishes. These facts follow from the coordinate factors
\[
\sum_{u=0}^{26}X^u,\qquad (1+X+X^2)\sum_{v=0}^8X^{9v}.
\]
Squaring a root of odd order preserves its order, so the mask identity \eqref{eq:mask-A} proves the asserted $3$-primary index set. For the $5$-primary coordinate the factors are
\[
\sum_{j=0}^{24}X^{5j},\qquad\sum_{u=0}^{24}X^u.
\]
Both vanish at order $25$. Only the second vanishes at order $5$, and only the first vanishes at order $125$. This proves the remaining index set in \eqref{eq:example-pure-divisors}.

Condition (T1) in this group would require
\[
|A|=2^{|I_2(A)|}3^{|I_3(A)|}5^{|I_5(A)|}.
\]
The right-hand side is $2^3\cdot3^2\cdot5=360$, whereas $|A|=10800$, so (T1) fails. Condition (T2) requires $\Phi_d\mid m_A$ whenever $d$ is a product of selected pure prime powers from different primes. Every such mixed product contains either a $3$-primary factor of order $3$ or $27$, or the $5$-primary factor of order $25$. Both base masks vanish at any character having one of these components, because $F_0$ and $F_1$ are Cartesian products in their CRT coordinates. The even--odd lift preserves the order of these odd-primary components. Thus both terms on the right-hand side of \eqref{eq:mask-A} vanish at a primitive $d$th root. This proves (T2), including the products involving all three primes.

\par\begingroup
The failure of (T1) gives a further certificate that $A$ does not tile $\Z_N$. Indeed, in a tiling of $\Z_N$ every prime-power cyclotomic divisor of a set mask has order dividing $N$, and (T1) is necessary \cite[Lemma 2.1(2) and Theorem B1]{CM}. Together with the direct nonspectrality proof, the construction gives a lonely weak tile that has a rational positive-definite weak complement in a cyclic group. It supplies explicit negative answers to \cite[Problems 1.1 and 1.2]{functional}, with the failure of the proposed Coven--Meyerowitz extension already occurring in the set factor. The earlier lonely pd-tile in \cite{lonely} was constructed in a noncyclic group from higher-dimensional examples of a nonspectral tile and a spectral nontile.

Kiss, Marshall, Matolcsi and Somlai \cite[Theorems 1.3 and 1.4]{KMMM} construct a set tile with a normalized nonnegative rational weak complement whose mask satisfies ordinary (T1) and fails (T2). The explicit perturbative complements there are not positive definite. In the present example, the set factor $A$ has a positive-definite rational complement, satisfies (T2) relative to its cyclic period, and fails (T1).

The example shows that pd-tiling alone can allow both a failure of tiling and a failure of spectrality in a finite cyclic group. A spectrum would impose additional orthogonality conditions, and the five forced prime-power divisors in \eqref{eq:pure-differences} are incompatible with its cardinality. Determining whether every spectral subset of this same group tiles requires a separate argument.
\par\endgroup

\Needspace{5\baselineskip}
\section*{Acknowledgements}
Shilei Fan was supported by the National Natural Science Foundation of China (grant Nos.~12331004 and~12231013).
Gergely Kiss was supported by the Hungarian National Research Fund (OTKA), Starting Grant No.\ 150576.

The authors used ChatGPT to assist with developing and checking parts of the arguments in \cref{sec:missing}, particularly \cref{lem:fixed} and the surrounding steps, and with the computational search for the example in \cref{sec:construction}. It also assisted with clarifying the exposition and preparing the tables. The authors take responsibility for the final manuscript.

\bigskip
\par\begingroup
\small
\noindent\textsc{Shilei Fan}\\
School of Mathematics and Statistics, and Hubei Key Laboratory of Mathematical Sciences,
Central China Normal University, Wuhan 430079, China;\\
Key Laboratory of Nonlinear Analysis and Applications (Ministry of Education),
Central China Normal University, Wuhan 430079, China.\\
\textit{Email:} \href{mailto:slfan@ccnu.edu.cn}{\nolinkurl{slfan@ccnu.edu.cn}}

\medskip
\noindent\textsc{Gergely Kiss}\\
Corvinus University of Budapest, Department of Mathematics,\\
Fővám tér 13--15, H-1093 Budapest, Hungary;\\
HUN-REN Alfréd Rényi Institute of Mathematics,\\
Reáltanoda utca 13--15, H-1053 Budapest, Hungary.\\
\textit{Email:} \href{mailto:kiss.gergely@renyi.hu}{\nolinkurl{kiss.gergely@renyi.hu}}
\par\endgroup
\end{document}